\documentclass{amsart}
\usepackage[normalem]{ulem}
\usepackage{amssymb,epsfig,mathrsfs,mathpazo,scalerel,url,amsthm,thmtools,bbm}
\usepackage{xcolor}
\usepackage{stmaryrd}
\usepackage{epsfig,bm}
\usepackage[multiple]{footmisc}
\usepackage{accents} 
\usepackage{mathtools} 

\usepackage{numprint}
\usepackage{arydshln, booktabs, makecell, pbox, tabularx}
\usepackage{enumitem}
\usepackage{graphicx, caption, subcaption}

\usepackage[section]{placeins}

\newtheorem{theorem}{Theorem}[section]
\newtheorem{lemma}[theorem]{Lemma}

\declaretheorem[style=remark,qed=$\vartriangle$,sibling=theorem]{remark}
\numberwithin{equation}{section}

\newcommand{\R}{\mathbb R}

\newcommand{\N}{\mathbb N}

\newcommand{\cP}{\mathcal P}

\newcommand{\cX}{\mathcal X}
\newcommand{\cE}{\mathcal E}

\newcommand{\cL}{\mathcal L}
\newcommand{\cS}{\mathcal S}

\newcommand{\cU}{\mathcal U}

\newcommand{\cJ}{\mathcal J}
\newcommand{\cR}{\mathcal R}

\newcommand{\Lis}{\cL\mathrm{is}}
\newcommand{\Ham}{\mathcal{H}}

\newcommand{\identity}{\mathrm{Id}}

\DeclareMathOperator{\divv}{div}

\newcommand{\be}{\begin{equation}}
\newcommand{\ee}{\end{equation}}

\newcommand{\tria}{{\mathcal T}}

\newcommand{\nonextendedtrial}{\hat{\mathcal{U}}}
\newcommand{\nonextendedtest}{\hat{\mathcal{V}}}
\newcommand{\extendedtrial}{\mathcal{U}}
\newcommand{\extendedrange}{\mathcal{V}}
\newcommand{\extendedtest}{\mathcal{Y}}
\newcommand{\spatialB}{B}
\newcommand{\fullB}{\mathcal{B}}
\newcommand{\projectiontemporal}{Q_t^\delta}
\newcommand{\projectionspatial}{Q_x^\delta}
\newcommand{\projectionH}{\cP_x^\delta}
\newcommand{\projectionHtemporal}{\cP_t^\delta}

\newcommand{\regularityindex}{r}

\newcommand{\spdpartA}{A_+}
\newcommand{\nonspdpartA}{A_-}

\newcounter{assumptioncounter}

\newlist{assumptions}{enumerate}{1}
\setlist[assumptions]{
    label=\textbf{A\arabic*.},
    ref=\textbf{A\arabic*},
    before=\setcounter{enumi}{\value{assumptioncounter}},
    after=\setcounter{assumptioncounter}{\value{enumi}}
}

{\par\begin{samepage}%
\begin{tabbing}\ttfamily%
 \hspace*{5mm}\=\hspace{3ex}\=\hspace{3ex}\=\hspace{3ex}\=\hspace{3ex}%
\=\hspace{3ex}\=\hspace{3ex}\=\hspace{3ex}\=\hspace{3ex}\kill}%
{\end{tabbing}\end{samepage}}

\makeatletter
\@namedef{subjclassname@2020}{%
  \textup{2020} Mathematics Subject Classification}
\makeatother

\title[A priori estimates and post-processing for the Continuous Galerkin method]{A priori estimates and post-processing for the Continuous Galerkin method for hyperbolic systems}

\date{\today}

\author{Silke Glas, Harald Monsuur}

\address{
University of Twente
}
\email{s.m.glas@utwente.nl, harald.monsuur@utwente.nl}


\begin{document}
\begin{abstract}
    In this article we study Hamiltonian systems arising from hyperbolic equations, such as the wave equation or the biharmonic plate equation. We establish well-posedness with respect to natural norms, and prove stability bounds.

    For the continuous Galerkin method we prove a discrete version of the same stability bound. This stability bound is valid on a scale of spaces of varying spatial regularity. This bound is used to prove two results. Firstly, we prove a priori convergence rates for the continuous Galerkin method. Secondly, we show that a post-processed solution converges with an extra order in time.
\end{abstract}
\maketitle
\section{Introduction}
\label{section:introduction}

Let $H$ and $V$ be separable Hilbert spaces such that $V\hookrightarrow H$ is dense. After identifying $H$ with its dual $H'$, we obtain the Gelfand triple
\begin{align}\label{eq: Gelfand triple intro}
    V\hookrightarrow H\hookrightarrow V'.
\end{align}
One particular example reads as $H=L_2(\Omega)$, and $V=H_0^1(\Omega)$, with $\Omega\subset \R^d$ being a Lipschitz domain.

Let $I=[0,T]$. In this article we consider Hamiltonian systems of the following form: find $(q,p)\colon I\to V\times V$, such that
\begin{equation}\label{eq: system introduction}
    \begin{aligned}
    \partial_t q - p &= g \\
    \partial_t p + Aq &= f\\
    q(0) = q_0, \;&p(0) = p_0.
    \end{aligned}
\end{equation} 
Here $A(t)\colon V\to V'$, $t\in I$, is a symmetric positive definite operator. Examples of such equations include the wave equation and the biharmonic plate equation. 


\subsection{Continuous problem}
This paper starts with an analysis of the continuous problem~\eqref{eq: system introduction}. Well-posedness of this system is well known and follows from results from~\cite{185}. That is, there exists a unique solution to~\eqref{eq: system introduction} whenever $f\in L_2(I;H)$, $g=0$, $q_0\in V$ and $p_0\in H$. 

From a numerical point it can be interesting to compute residuals for discrete solutions. For example, in reduced basis methods, residual-based a posteriori error estimators can be evaluated at cost proportional to the size of the reduced system, if the original system admits an offline-online decomposition. However, the result stated above is not particularly useful since we usually cannot expect the spatial part of the residual of the second equation of~\eqref{eq: system introduction} to reside in $H$. 

Using techniques from~\cite{feuerle2025unified}, we extend the well-posedness to spaces that are more convenient. That is, we measure the norm of $f$ in $L_1(I;V')$, the norm of $g$ in $L_1(I;H)$, and the initial data $q_0$, and $p_0$ is measured in $H$ and $V'$ respectively. The choice of these spaces is motivated by the fact that they control the $L_\infty(I;H)\times L_\infty(I;V')$-norm of $(q,p)$. The proof of this result also forms the basis of the discrete stability result for the continuous Galerkin method introduced below.

\subsection{Numerical analysis}
Designing reliable numerical methods for hyperbolic PDEs can be challenging. One of the reasons for this is the lack of uniform inf-sup stability with respect to natural norms, see \cite[Theorem~4.2.23]{Zank2020InfSup}. One consequence is that numerical methods using standard discrete spaces are often only conditionally stable. See for example the case of continuous piecewiselinear polynomials in~\cite[Remark~4.9]{ZankSteinbach2020}, and the case of maximal regularity splines in~\cite[Theorem~5.9]{FerrariFraschini2026Stability}. In \cite{HulbertHughes1990SpaceTime} nonphysical oscillations where also observed for discontinuous Galerkin methods. 

To overcome this issue, various stabilization techniques have been proposed. For example in~\cite{Steinbach2019} an unconditionally stable method using continuous piecewise linear polynomials is presented, which was extended to higher-order polynomials in~\cite{Zank2021HigherOrder}. For maximal regularity splines stabilization techniques where proposed in~\cite{FraschiniEtAl2024UnconditionallyStable} and analyzed in~\cite{FerrariFraschini2026Stability}. For stable discontinuous Galerkin methods we refer to~\cite{Walkington2014,DongMascottoWang2026}.
Other approaches transform the test functions using the modified Hilbert transform in~\cite{LoescherSteinbachZank2022NumericalResults}, or using the Morawetz multiplier in~\cite{BignardiMoiola2025Coercive}. We also refer to~\cite{FerrariPerugia}, where a stable numerical scheme is studied that is equivalent to the continuous Galerkin method.

A natural solver for Hamiltonian systems is the continuous Galerkin method. This method is unconditionally stable, already without using stabilization techniques. The continuous Galerkin method employs a trial space that is continuous in time, and a test space that is discontinuous in time. By design, this method can be solved using time-stepping, and it preserves the Hamiltonian at gridpoints of the discretization. The latter makes this method especially suitable for long-time calculations, where accuracy may be less important than the physical nature of the solution.

There is an extensive amount of literature on the continuous Galerkin method. The continuous Galerkin method was first applied to the wave equation in \cite{FrenchPeterson1991}, and analyzed by the same authors in~\cite{french_peterson}. Many other analyses for the wave equation have appeared also in~\cite{BalesLasiecka1994, BalesLasiecka1995,KarakashianMakridakis, ZhaoLi2016, FerrariFraschiniLoliPerugia2025,gomez}. See also the analysis for the biharmonic wave equation in~\cite{BAUSE2022208}, and the analysis for the Schrödingers equation in~\cite{KarakashianMakridakis1999ContinuousGalerkin}. Let $(q^\delta, p^\delta)$ denote the solution produced by the continuous Galerkin method. These papers show a priori estimates of the form 
\begin{align*}
    \|(q,p)-(q^\delta, p^\delta)\|_{L_\infty(I;H)\times L_\infty(I;H)}\lesssim \tau^{k+1} + h^{\ell+1},
\end{align*} 
where $k$ and $\ell$ are the polynomial degrees in time and space respectively of the approximation space, $\tau$ is the temporal mesh size, and $h$ the spatial mesh size. Here, the hidden constant depends on the solution $(q,p)$.

Our work builds on the variational analysis provided in~\cite{gomez}, which avoids a Gronwall-type estimate resulting in a stability estimate that is independent of the final time $T$. In this paper, we extend this analysis by including a scale of norms in space.
For example, one of the stability results we show reads as 
\begin{align}\label{eq: stability estimate introduction}
    \|(q^\delta, p^\delta)\|_{L_\infty(I;H)\times L_\infty(I; V')}\lesssim  \|(g, f)\|_{L_1(I; H)\times L_1(I; V')} + \|q^\delta(0)\|_{H} + \|p^\delta(0)\|_{V'}, 
\end{align}
which, under suitable regularity assumptions on the operator $A$, can be used to show the \emph{a priori} error estimate 
\begin{align*}
    \|(q,p)-(q^\delta, p^\delta)\|_{L_\infty(I;V')\times L_\infty(I;V')}\lesssim \tau^{k+1} + h^{\ell+2}.
\end{align*} 
The other stability estimates result in error estimates in the $L_\infty(I; H^s)\times L_\infty(I; H^s)$-norm, where $H^s = [H, V]_{s, 2}$, for $0<s\leq 1$, is defined using interpolation, and $H^s = (H^{-s})'$ for $-1\leq s<0$. We note that these result remain valid if lower order terms of $A$ depend Lipschitz-continuously on time. 

As a further application of the stability estimate~\eqref{eq: stability estimate introduction}, we prove that a post-processed solution converges with an extra order in time. This result has already been proved for a closely related post-processed solution in~\cite{Bause_postprocessing} when the error is measured in $L_\infty(I;H)\times L_\infty(I;H)$. In this paper we extend this result to $L_\infty(I; H^s)\times L_\infty(I; H^s)$, for $-1\leq s\leq 1$.

\subsection{Outline}
In Section~\ref{section: Variational framework} we introduce the Hamiltonian formulation. We show well-posedness with respect to conveniently chosen norms, and provide a stability estimate. In Section~\ref{section: cg method} we introduce the continuous Galerkin method for solving the Hamiltonian system. In Section~\ref{section: error estimates}, we prove stability estimates for the continuous Galerkin method. Using these stability estimates, we show a priori error bounds, and error bounds for a post-processed solution. In Section~\ref{section: examples}, we provide different Hamiltonian PDEs that satisfy the assumptions made in this work. Section~\ref{section: Numerics} concludes with some numerical experiments.

\subsection{Notation}
Let $\Omega\subset \R^d$ and let $\tria^\delta$ be some conforming subdivision of $\Omega$. For $T\in \tria^\delta$, let $\mathbbm{P}_k(T)$ denote the space of polynomials of degree at most $k$ on $T$. We define
\begin{align*}
    \cS^{-1,k}_{\tria^\delta}:=\{u\in L_2(\Omega)\colon u|_{T}\in \mathbbm{P}_k(T);\,T\in \tria^\delta \},
\end{align*}
and 
\begin{align*}
    \cS^{0,k}_{\tria^\delta}:=\cS^{-1,k}_{\tria^\delta}\cap H^1(\Omega).
\end{align*}

For normed linear space $E$ and $F$, by $\mathcal{L}(E,F)$ we denote the normed linear space of bounded linear mappings from $E$ to $F$, and by $\Lis(E,F)$ its subset of boundedly invertible linear mappings from $E$ to $F$.

By $C \lesssim D$ we will mean that $C$ can be bounded by a multiple of $D$, unless explicitly stated otherwise, \emph{independently} of parameters which $C$ and $D$ may depend on, such as discretisation index $\delta$.
Furthermore, $C \gtrsim D$ is defined analogously as $D \lesssim C$, and $C\eqsim D$ as $C\lesssim D$ and $C \gtrsim D$.


\section{Variational framework}\label{section: Variational framework}
We first introduce the variational framework in which the wave equation can be shown to be well-posed. Let $V$ and $H$ be separable Hilbert spaces such that $V\hookrightarrow H$ is dense. After identifying $H$ with its dual $H'$, we obtain the Gelfand triple
\begin{align*}
    V\hookrightarrow H\hookrightarrow V'.
\end{align*}
We use the notation $\langle \cdot, \cdot\rangle_H$, both to denote the scalar product on $H\times H$ and its unique continuous extension to the duality pairing on $V'\times V$. 

Let $H^s := [H, V]_{s,2}$, with $s\in [0,1]$, be defined using interpolation (for a definition, see \cite[Chapter~1, Section~2.1]{185}). We set $H^{-s}:=(H^s)'$.

Let $I = [0,T]$ be a time interval, where $T<\infty$. We consider a time-dependent bilinear form $a(t;\cdot, \cdot)\colon V\times V\to \mathbb{R}$ such that
\begin{itemize}
    \item For all $u,v\in V$, the function $t\mapsto a(t;u,v)$, is continuously differentiable on $[0,T]$.
    \item There exists $\alpha>0$ and $\lambda\in \R$ such that
    \begin{align}\label{eq: Garding}
        a(t, v, v) + \lambda \|v\|^2_{H} \geq \alpha \|v\|_V^2,\quad \mbox{for all } v\in V.
    \end{align} 
\end{itemize}
Let $A(t)=A'(t)\in\mathcal{L}(V,V')$ be defined by $\langle A(t)u,v\rangle_H = a(t; u, v)$. The wave equation reads as finding $u$ such that 
\begin{subequations}\label{eq: wave and initial}
\begin{align}\label{eq: wave}
    \partial_{tt}u(t) + A(t) u(t) = f(t), \quad t\in I,
\end{align}
with initial data 
\begin{equation}\label{eq: wave initial}
    \begin{cases}
        u(0) &= u_0,\\
        \partial_t u(0)&= v_0.
    \end{cases}
\end{equation}
\end{subequations}
At this stage, we have not yet specified the function spaces to which $u$ and the data $(f,u_0,v_0)$ belong. The following result, due to~\cite{185}, establishes the well-posedness of the problem under natural assumptions on the data.
\begin{theorem}{\cite[Ch.~3, Thm~8.1]{185}.}\label{theorem: Lions Magenes}
    Let $f\in L_2(I; H)$, $u_0\in V$ and $v_0\in H$. There exists a unique $u\in L_2(I;V)\cap H^1(I;H)\cap H^2(I;V')$ that satisfies~\eqref{eq: wave} and~\eqref{eq: wave initial}.
\end{theorem}

\subsection{Hamiltonian systems}
In this work we are interested in the analysis of symplectic time-integrators. The natural variational framework for such an analysis is that of Hamiltonian systems. We will consider the system
\begin{subequations}\label{eq: Hamiltonian system}
\begin{align}
    \partial_t q - p &= g \label{eq: Hamiltonian system a}\\
    \partial_t p + Aq &= f\\
    q(0) = q_0, \;&p(0) = p_0,
\end{align} 
\end{subequations}
where we suppressed the time-dependence of $A$.

By writing $q = u$ and $p=\partial_t u$ and setting $g=0$, the above system corresponds to~\eqref{eq: wave and initial}. Since~\eqref{eq: Hamiltonian system a} is generally not satisfied exactly by numerical solutions, we consider the more general system with nonzero $g$.
\begin{remark}
    Assume that $A$ is self-adjoint, $\lambda=0$, and $A$ and $f$ are independent of time. Define the Hamiltonian 
    \begin{align}\label{eq: definition Hamiltonian}
    \Ham_t(q,p):=\frac12\langle q, A q\rangle_H + \frac12\langle p, p\rangle_H - \langle f, q\rangle_H.        
    \end{align}
    In case $g=0$, solutions $(q,p)$ to~\eqref{eq: Hamiltonian system} preserve the Hamiltonian, that is 
    \begin{align*}
        \Ham_0(q(0), p(0)) = \Ham_t(q(t), p(t)),
    \end{align*}
    for any $t\in [0,T]$. 
\end{remark}
\subsubsection{Well-posedness}
We will now turn to the well-posedness of the above Hamiltonian system. First we will make use of Theorem~\ref{theorem: Lions Magenes} to show well-posedness, but with spaces that require a fair amount of regularity. After showing this result, we show a formulation using spaces with less regularity. 

To define the trial space for our first well-posedness result, we need the following well-known result from~\cite[Ch.~XVIII]{63}.
\begin{lemma}\label{lemma: lions magenes}
Let $X$ be a Hilbert space. The embedding $H^1(I; X)\hookrightarrow C(\overline I; X)$ is continuous.
\end{lemma}
Furthermore, we need the following observation that can be found in~\cite[Theorem~4.5]{BERGGREN202190}.
\begin{lemma}\label{lemma: Hilbert space}
    Let $X,Y,Z$ be Hilbert spaces with continuous embedding $Z\hookrightarrow Y$. Let $T\colon X\to Y$ be linear and continuous. Then, $W:=\{x\in X\,|\,Tx\in Z\}$ equipped with the graph norm
    \begin{align*}
        \|w\|_W^2 := \|w\|_X^2 + \|Tw\|_Z^2,
    \end{align*}
    is a Hilbert space.
\end{lemma}
Define the space
\begin{align*}
    \tilde\cU = (L_2(I;V)\cap H^1(I;H))\times (L_2(I;H)\cap H^1(I;V')),
\end{align*}
and set
\begin{align*}
    \nonextendedtrial&=\{(q, p)\in \tilde \cU \colon \partial_t q - p \in H^1(I;H), \partial_t p+Aq\in L_2(I;H), q(0)\in V, p(0)\in H\}\\ 
    \nonextendedtest&=H^1(I;H)\times L_2(I;H).
\end{align*}
\begin{lemma}
    The space $\nonextendedtrial$, equipped with the graph norm, is a Hilbert space. 
\end{lemma}
\begin{proof}
    Set
    \begin{align*}
        Y &:= L_2(I;H)\times L_2(I;V')\times H\times V',\\
        Z &:= H^1(I;H)\times L_2(I;H)\times V\times H.
    \end{align*}
    Then $Z\hookrightarrow Y$ continuously. Define $T\colon\tilde\cU\to Y$ by
    \begin{align*}
        T(q,p) := \bigl(\partial_t q-p,\ \partial_t p+Aq,\ q(0),\ p(0)\bigr).
    \end{align*}
    The first two components of $T$ are bounded by the definition of $\tilde\cU$. Lemma~\ref{lemma: lions magenes}
    with $X=H$ and $X=V'$, respectively, shows boundedness of the last two components of $T$.

    By definition,
    \[
        \nonextendedtrial = \{(q,p)\in\tilde\cU \mid T(q,p)\in Z\}.
    \]
    Lemma~\ref{lemma: Hilbert space} therefore implies that
    $\nonextendedtrial$ is a Hilbert space.
\end{proof}

We first define the bounded operator $\spatialB\in \mathcal{L}(\nonextendedtrial, \nonextendedtest)$ by 
\begin{align*}
    \spatialB(q,p) = (\partial_t q - p, \partial_t p + Aq).
\end{align*} 
By including the initial conditions we have that $\fullB\in \mathcal{L}(\nonextendedtrial, \nonextendedtest\times V\times H)$ where $\fullB$ is defined as
\begin{align}\label{eq: definition fullB}
    \fullB(q,p) = (\spatialB(q,p), q(0), p(0)).
\end{align}
The next lemma shows that this operator is an isomorphism.
\begin{lemma}
We have $\fullB\in \Lis(\nonextendedtrial,\nonextendedtest \times V\times H)$.
\end{lemma}
\begin{proof}
    We see immediately from the definition of the spaces that $\fullB$ is bounded. It remains to show that it is a bijection.

    \emph{Injectivity:} Let $(q,p) \in \nonextendedtrial$ such that $\fullB(q,p)=0$. Since $\partial_t q = p$, it holds that $\partial_{tt} q+Aq = 0 \in L_2(I;H)$, with $q(0)=\partial_t q(0)=0$. From Theorem~\ref{theorem: Lions Magenes}, we conclude that $q=0$, which in turn implies $p=0$.

    \emph{Surjectivity:} Let $((g, f), q_0, p_0)\in \nonextendedtest \times V\times H$. From Theorem~\ref{theorem: Lions Magenes}, we know that there is a $q\in L_2(I;V)\cap H^1(I;H)\cap H^2(I;V')$ such that $\partial_{tt}q + Aq = f + \partial_t g$, with $q(0)=q_0$ and $\partial_t q(0) = p_0 + g(0)$. Define $p = \partial_t q - g\in L_2(I;H)\cap H^1(I;V')$, so that $p(0) = p_0\in H$. Furthermore, $\partial_t q-p = g\in H^1(I;H)$ and $\partial_t p+Aq = f\in L_2(I;H)$, so that $(q,p)\in \nonextendedtrial$.
\end{proof}

\subsection{Expanding the test space}
To obtain a variational framework that is more suitable for numerical methods, we need to allow solutions that have less Sobolev regularity. To achieve this, we enrich the range of the operator $\fullB$. Namely, we define the space 
\begin{align*}
    \extendedrange = L_1(I;H)\times L_1(I;V'),
\end{align*}
and set the range of the operator to be $\extendedrange\times H\times V'$.  
Furthermore, we define the graph-norm
\begin{align*}
    \|\cdot \|_{\extendedtrial}:=\|\fullB\cdot\|_{\extendedrange\times H\times V'},
\end{align*}
and set
\begin{align*}
    \extendedtrial = \overline{\nonextendedtrial}^{\|\cdot \|_{\extendedtrial}},
\end{align*}
as the completion of $\nonextendedtrial$ with respect to the norm $\|\cdot \|_{\extendedtrial}$. 
We have the following result.
\begin{lemma}
    It holds that $\fullB\in \Lis(\extendedtrial, \extendedrange\times H\times V')$ is an isometry.
\end{lemma}
\begin{proof}
    This result can also be deduced from \cite[Theorem~2.2]{feuerle2025unified}. However, for completeness we include a short proof.
    
    Since $(\nonextendedtrial, \|\cdot \|_{\extendedtrial})$ is an normed space, it follows immediately that $\extendedtrial$ is a Banach space.
    
    Let $u\in \extendedtrial$, then $u$ is represented by a Cauchy sequence $(u_n)_{n\in \N}$ in ($\nonextendedtrial, \|\cdot \|_\extendedtrial)$. It follows that $(\fullB u_n)_{n\in \N}$ is Cauchy in $\extendedrange \times H\times V'$ and we have $\fullB u = \lim_{n\to \infty}\fullB u_n$. 

    Noting that $$\|u\|_{\extendedtrial} := \lim_{n\to \infty}\|u_n\|_\extendedtrial = \lim_{n\to \infty}\|\fullB u_n\|_{\extendedrange\times H\times V'} = \|\lim_{n\to \infty}\fullB u_n\|_{\extendedrange\times H\times V'} = \|\fullB u\|_{\extendedrange\times H\times V'}$$ shows that $\fullB$ is an isometry onto its range. 

    Lastly, since $\nonextendedtest\times V\times H$ is dense in $\extendedrange\times H\times V'$, the operator $\fullB$ must be surjective.
\end{proof}
In the following we will write $\extendedtest = \extendedrange'$ for convenience.
\subsection{An embedding result}\label{section: continuous embedding}
Initially, it is not clear what the norm $\|\cdot\|_{\extendedtrial}$ actually entails. Therefore, it is of interest to find a space $\cX$ for which the embedding $\extendedtrial\hookrightarrow\cX $ is continuous. Given such an embedding, error estimates in the $\extendedtrial$-norm result in error estimates in the $\cX$-norm. 

The following theorem is devoted to establishing such an embedding under the assumption that $A$ is self-adjoint.
\begin{theorem}\label{theorem: embedding}
    Assume that $A$ is self-adjoint. Define
    \begin{align*}
        \cX := L_\infty(I;H)\times L_\infty(I;V').    
    \end{align*}
    Then, we have 
    \begin{align}\label{eq: continuous embedding}
    \|(q,p)\|_\cX \lesssim \|\fullB(q,p)\|_{\extendedrange\times H\times V'},
    \end{align}
    that is, the embedding $\extendedtrial\hookrightarrow\cX $ is continuous.
\end{theorem}
\begin{proof}
    For $t\in I$, define the operator $\spdpartA \colon V\to V'$ by $\spdpartA (t):=A(t)+\lambda \identity$. Then, $\spdpartA (t)$ is self-adjoint and positive definite. Hence, we can define the equivalent norm $\|\cdot\|_{V_t}:=\langle \spdpartA (t)\cdot, \cdot\rangle_H^{1/2}$ on $V$.

    Given $(q,p)\in \extendedtrial$, for any $t\in I$, let $y:=(q, \spdpartA ^{-1}p)\cdot \mathbbm{1}_{[0,t]}\in \extendedtest$. 
    Then, we compute
    \begin{equation}\label{eq: computation B(q,p)(y)}
    \begin{aligned}
        (B(q,p))(y)&=\int_0^t\langle \partial_t q - p, q\rangle_H + \langle\partial_t p + Aq, \spdpartA ^{-1}p\rangle_H\\
        &=\int_0^t\langle \partial_t q, q\rangle_H - \langle p, q\rangle_H + \langle \partial_t p, \spdpartA ^{-1}p\rangle_H + \langle q, (\spdpartA -\lambda \identity)\spdpartA ^{-1}p\rangle_H \\
        &=\int_0^t \frac12\left(\partial_t\|q\|_{H}^2 + \partial_t\|p\|_{V_t'}^2\right) - \langle q, \lambda \spdpartA ^{-1}p\rangle_H - \frac12\langle p, (\partial_t \spdpartA ^{-1})p\rangle_H\\
        &=\frac12(\|q(t)\|^2_{H} + \|p(t)\|_{V_t'}^2 -\|q(0)\|^2_{H} - \|p(0)\|_{V_0'}^2) \\&\qquad- \int_0^t \langle q, \lambda \spdpartA ^{-1}p\rangle_H-\frac12 \langle p, (\partial_t \spdpartA ^{-1})p\rangle_H.
    \end{aligned}
    \end{equation}
    Since $\{\partial_t \spdpartA (\tau)\}_{\tau\in I}$ is uniformly bounded in $\mathcal{L}(V', V)$ and continuously differentiable, as mentioned in \cite[Theorem~9.3]{185}, we have that $$\|(\partial_t \spdpartA ^{-1})p(\tau)\|_{V}\lesssim \|p(\tau)\|_{V'},$$
    for all $\tau\in I$. 
Hence, we can bound
    \begin{align}\label{eq: estimate (partial_t A0)}
        \int_0^t \langle p, (\partial_t \spdpartA ^{-1})p\rangle_H\lesssim \int_0^t \|p\|_{V'}^2.
    \end{align}
    Furthermore, we can bound
    \begin{align}\label{eq: estimate B(q,p)(y)}
        (B(q,p))(y)\lesssim \|B(q,p)\|_{L_1(I;H)\times L_1(I; V')}(\|q\|_{L_\infty(I;H)}^2+\|p\|^2_{L_\infty(I; V')})^\frac12,
    \end{align}
    and 
    \begin{align}\label{bound (A-A0)}
        \int_0^t \langle \lambda q, \lambda \spdpartA ^{-1}p\rangle_H\lesssim \int_0^t \|q\|_{V'}^2 + \|p\|_{V'}^2.
    \end{align}
    Combining~\eqref{eq: computation B(q,p)(y)}--\eqref{eq: estimate B(q,p)(y)}, and applying Young's inequality, we obtain the estimate
    \begin{equation}\label{eq: before gronwall}
        \begin{aligned}
        \|q(t)\|^2_{H} + \|p(t)\|_{V'}^2&\lesssim \frac{1}{2\eta}\|B(q,p)\|_{L_1(I;H)\times L_1(I; V')}^2 + \|q(0)\|^2_{H} + \|p(0)\|_{V'}^2 \\&\;\;+ \frac{\eta}{2}(\|q\|_{L_\infty(I;H)}^2+\|p\|^2_{L_\infty(I; V')}) + \int_0^t\|q(\tau)\|_{H}^2 + \|p(\tau)\|_{V'}^2d\tau.
        \end{aligned}
    \end{equation}
    Since the above is valid for all $t\in I$, upon applying Gronwall's lemma, we obtain
    \begin{equation}
        \begin{aligned}
        \|q(t)\|^2_{H} + \|p(t)\|_{V'}^2 &\lesssim e^{T}\Bigl\{\frac{1}{2\eta}\|B(q,p)\|_{L_1(I;H)\times L_1(I; V')}^2 + \|q(0)\|^2_{H} + \|p(0)\|_{V'}^2 \\&\qquad+ \frac{\eta}{2}(\|q\|_{L_\infty(I;H)}^2+\|p\|^2_{L_\infty(I; V')})\Bigr\}.
        \end{aligned}
    \end{equation}
    After taking the supremum over $t\in I$, and choosing $\eta$ sufficiently small, we obtain the desired estimate~\eqref{eq: continuous embedding}.
\end{proof}
\begin{remark}
    Sometimes the use of the Gronwall lemma can be avoided, so that the bound~\eqref{eq: continuous embedding} does not depend on $T$. For example, if $A$ is a constant operator with $\lambda=0$, \eqref{eq: before gronwall} reduces to 
    \begin{align*}
        \|q(t)\|_{H}^2 + \|p(t)\|_{V'}^2&\lesssim \frac{1}{2} \|B(q,p)\|_{L_1(I;H)\times L_1(I; V')}^2 + \|q(0)\|_H^2 + \|p(0)\|_{V'}^2 \\&\qquad + \frac{1}{2}(\|q\|_{L_\infty(I;H)}^2+\|p\|^2_{L_\infty(I; V')}).
    \end{align*}
    Then, by taking the supremum over $t\in I$, we can absorb the last term into the left-hand side, and obtain the desired estimate~\eqref{eq: continuous embedding}.
\end{remark}

\section{Continuous Galerkin method}\label{section: cg method}
In this section we recall the continuous Galerkin method for solving~\eqref{eq: Hamiltonian system}, with $g=0$. 
Consider a temporal discretization $\cJ^\delta$ of the interval $I=[0,T]$ consisting of intervals $I_n:=[t_{n-1}, t_n]$, where $n=1,\ldots, N$. Fix a $k\in\N$ as the polynomial degree in time. Let $V^\delta\subset V$ be a finite-dimensional subspace.
Define the trial and test spaces
$$X^\delta = \cS^{0,k}_{\cJ^\delta}\otimes V^\delta$$ and 
$$W^\delta =\cS^{-1,k-1}_{\cJ^\delta}\otimes V^\delta.$$ 
We set $U^\delta = X^\delta\times X^\delta$ and $Y^\delta = W^\delta\times W^\delta$.

The continuous Galerkin method seeks $(q^\delta, p^\delta)\in U^\delta$ that satisfy
\begin{equation}\label{eq: space-time full}
    \begin{aligned}
        \int_{0}^{T} \langle\partial_{t}q^\delta(t) - p^\delta(t), y_1^\delta\rangle_H dt&= 0\\
        \int_{0}^{T}\langle \partial_t p^\delta(t) + A q^\delta(t), y_2^\delta\rangle_Hdt &= \int_{0}^{T}\langle f(t), y_2^\delta\rangle_Hdt,
    \end{aligned}
\end{equation}
for all $(y_1^\delta, y_2^\delta)\in Y^\delta$, and 
\begin{subequations}\label{eq: initial condition}
    \begin{align}
    \langle q^\delta(0), \chi_1^\delta\rangle_V= \langle q_0, \chi_1^\delta\rangle_V, \quad \chi_1^\delta\in V^\delta.\\
    \langle p^\delta(0), \chi_2^\delta\rangle_V =  \langle p_0, \chi_2^\delta\rangle_V, \quad \chi_2^\delta\in V^\delta.
\end{align}
\end{subequations}
The space-time form~\eqref{eq: space-time full} can also more conveniently be written as
\begin{align}\label{eq: space-time B}
    (\spatialB(q^\delta,p^\delta))(y_1^\delta, y_2^\delta) = f(y_2^\delta), \quad (y_1^\delta, y_2^\delta)\in Y^\delta.
\end{align}
It is well known, that since the test space is discontinuous in time, the solution $(q^\delta, p^\delta)$ can be obtained using time-integration.
\begin{remark}
    Assume that $A$ is self-adjoint, and $A$ and $f$ are and independent of time. In this case, the solution $(q^\delta, p^\delta)$ preserves the Hamiltonian as defined in~\eqref{eq: definition Hamiltonian} at the gridpoints $t_n$ of $\cJ^\delta$, see for example~\cite{FRENCH1990}.
    
    Assume that $A$ is self-adjoint, and independent of time, but $f$ is time-dependent. Then, if the integrals involving $f$ are evaluated using the $k$-point Gauss--Legendre quadrature on each time interval, the method coincides with a
    Gauss--Legendre Runge--Kutta method, (see \cite[Section~3.4 and Appendix~A]{FerrariPerugia}, also for other possible quadrature rules). In that case, the method is known to be symplectic (see \cite{Lasagni1988,SanzSerna1988}), but the Hamiltonian need not be conserved.
\end{remark}

\section{A priori error estimates}\label{section: error estimates}

In this section we focus on obtaining an error estimates for the CG method. To achieve this, we rely on a discrete version of the embedding from Theorem~\ref{theorem: embedding}. This discrete version will be valid for a scale of spaces which allows for error estimates in stronger, or weaker norms, depending on the amount of spatial regularity available. We will prove a priori error estimates, and show that a post-processed solution converges with an extra order in time. 

Throughout this section, let $\projectionHtemporal \colon L_2(I)\to \cS_{\cJ^\delta}^{-1, k-1}$ denote the $L_2(I)$-projector onto $\cS_{\cJ^\delta}^{-1, k-1}$. 
The following lemmas will be used later.
\begin{lemma}{\cite[Thm.~18.16]{FEM1}.}\label{Lemma: Ls stability Pdelta}
    Let $s\in[1,\infty]$. There holds
    \begin{align}
        \|\projectionHtemporal  \phi\|_{L_s(I)}\lesssim \|\phi\|_{L_s(I)},\qquad \phi\in L_s(I)\cap L_2(I),
    \end{align}
    where the hidden constant may depend on $k$.
\end{lemma}
\begin{lemma}{\cite[Thm~4.5.11]{BrennerScott}.}\label{Lemma: inverse estimate}
There holds the estimate
\begin{align}
    \|\phi^\delta\|_{L_\infty(I_n)}\lesssim (t_n-t_{n-1})^{-\frac12} \|\phi^\delta\|_{L_2(I_n)}, \quad \phi^\delta\in \cS_{\cJ^\delta}^k,
\end{align}
where $I_n:=[t_{n-1},t_n]$.
\end{lemma}
In this section, we assume that $A$ is self-adjoint, and that we can split $A(t) = \spdpartA  + \nonspdpartA (t)$, where $\spdpartA $ is a constant symmetric positive definite operator, and 
\begin{align}\label{assumption: nonspdpartA weak}
    (\nonspdpartA (t)u)(v)\lesssim \|u\|_H\|v\|_{H}.
\end{align}
We (re)define
\begin{align}
    \langle \cdot, \cdot\rangle_V = \langle \spdpartA  \cdot, \cdot\rangle_H.
\end{align}
We further define $\spdpartA^\delta\colon V^\delta\to V^\delta$ by 
    $$
    \langle \spdpartA ^\delta u^\delta, v^\delta\rangle_H = (\spdpartA  u^\delta)(v^\delta),\quad v^\delta\in V^\delta.
    $$
We note that $\spdpartA^\delta$ is invertible. The operators $A^\delta$ and $\nonspdpartA^\delta$ are defined similarly.

We will assume that $\kappa^\delta\gtrsim 1$, where
    \begin{align}\label{assumption discrete dual norm}
        \kappa^\delta:=\inf_{\chi^\delta\in V^\delta}\sup_{\tilde \chi^\delta\in V^\delta}\frac{\langle \chi^\delta, \tilde \chi^\delta\rangle_H}{\|\chi^\delta\|_{V'}\|\tilde \chi^\delta\|_{V}}.
    \end{align}
In \cite[Lemma~6.2]{andreevparabolic} it was shown that $\kappa^\delta = \|\projectionH\|_{\mathcal{L}(V, V)}^{-1}$ where $\projectionH$ is the $H$-orthogonal projector onto $V^\delta$. 

For $s\in [-1,2]$, we define 
\begin{align}\label{eq: definition Hdelta norm}
    \|\chi^\delta\|_{H_\delta^s}:=\|(\spdpartA^\delta)^\frac{s}{2} \chi^\delta\|_H
    ,\quad \chi^\delta\in V^\delta.
\end{align}
This norm is used for technical convenience. That being said, we will use that this norm is equivalent with $H^s$ if $s\in [-1,1]$, which is what the lemma below establishes.
\begin{lemma}\label{lemma: equivalence of delta norms}
Assume that $\kappa^\delta\gtrsim 1$. If $s\in[-1,1]$, we have the equivalence of norms 
\begin{align}
    \|\chi^\delta \|_{H_\delta^s}\eqsim \|\chi^\delta\|_{H^s}, \quad \chi^\delta\in V^\delta.
\end{align}
\end{lemma}
\begin{proof}
    For $s=1$, the equivalence is immediate. 
    From~\eqref{assumption discrete dual norm}, for $\chi^\delta\in V^\delta$ there holds
    \begin{align}\label{eq: norm inv(Adelta) vdelta}
        \|(\spdpartA ^\delta)^{-\frac12}\chi^\delta\|_{H} = \sup_{\tilde \chi^\delta}\frac{\langle \chi^\delta, (\spdpartA^\delta)^{-\frac12}\tilde \chi^\delta\rangle_H}{\|\tilde \chi^\delta\|_H}=\sup_{\tilde \chi^\delta\in V^\delta}\frac{\langle \chi^\delta, (\spdpartA^\delta)^{-\frac12}\tilde \chi^\delta\rangle_H}{\|(\spdpartA^\delta)^{-\frac12}\tilde \chi^\delta\|_V}\eqsim \|\chi^\delta\|_{V'},
    \end{align}
    which establishes the equivalence for $s=-1$. 

    Furthermore, it follows that
    \begin{equation}\label{eq: Hdelta norm computation}
        \begin{aligned}
        \|\chi^\delta\|_{H_\delta^s} &= \|(\spdpartA^\delta)^{-\frac12} (\spdpartA^\delta)^{\frac{s}{2}+\frac12}\chi^\delta\|_{H}\\&\eqsim \|(\spdpartA^\delta)^{\frac{s}{2}+\frac12}\chi^\delta\|_{V'}\\&\eqsim \|\chi^\delta\|_{V'} + \|(\spdpartA^\delta)^{\frac{s}{2}+\frac12}\chi^\delta\|_{V'}.
        \end{aligned}
    \end{equation}
    Here the last equivalence follows since $\spdpartA^\delta$ is $H$-self-adjoint and its spectrum is bounded below uniformly by $\lambda_{\text{min}}>0$. To be precise, we can estimate
\begin{align*}
    \|\chi^\delta\|_{V'}
\eqsim \|(\spdpartA^\delta)^{-\frac12}\chi^\delta\|_H
\le \lambda_{\text{min}}^{-(\frac{s}{2}+\frac12)}\|(\spdpartA^\delta)^{\frac{s}{2}}\chi^\delta\|_H
\eqsim \|(\spdpartA^\delta)^{\frac{s}{2}+\frac12}\chi^\delta\|_{V'},
\end{align*}
where we used that $\frac{s}{2}+\frac12\geq0$. 

    The latter norm in~\eqref{eq: Hdelta norm computation} corresponds exactly to the norm defined in \cite[eq.~(3.2)]{ArioliLoghinDiscreteInterpolation}, where $X=V$, and $Y=V'$ (note that $s$ corresponds to $2\theta-1$).
    Furthermore, notice that 
    \begin{align*}
        \|\projectionH \chi\|_{V'}=\sup_{v\in V}\frac{\langle \projectionH \chi, v\rangle_H}{\|v\|_V} \leq \frac{1}{\kappa^\delta} \sup_{v\in V}\frac{\langle \chi, \projectionH v\rangle_H}{\|\projectionH v\|_V}\leq \frac{1}{\kappa^\delta} \|\chi\|_{V'},
    \end{align*}
    that is, $\projectionH$ is $V'$-stable. Then applying \cite[Lemma~2.3]{ArioliLoghinDiscreteInterpolation} with $I$ reading as $\projectionH$ finishes the proof.
\end{proof}

\begin{remark}\label{remark: assumption discrete dual norm}
    The assumption~\eqref{assumption discrete dual norm} is quite mild. Consider the explicit case with $H=L_2(\Omega)$, $V=H_0^1(\Omega)$, and $V^\delta = \cS_{\tria^\delta}^{0,p}\cap H_0^1(\Omega)$, where $\Omega\subset\R^d$, and $\tria^\delta$ is a conforming mesh. Then, in many cases $\|\projectionH\|_{\mathcal{L}(V, V)}^{-1}$ is guaranteed to be uniformly bounded (see, for example \cite[Theorem~1]{CarstensenL2projection}, or \cite[Main Result~2]{GaspozL2projection}).

    Furthermore, if $s\in [0,1]$, the inequality $\|\cdot \|_{H_\delta^s}\gtrsim\|\cdot\|_{H^s}$ holds, already without assuming~\eqref{assumption discrete dual norm}. 
\end{remark}
\subsection{Discrete embeddings}
The discrete embedding is obtained by a modification of the proof of the continuous embedding. For proving the theorem, we require the discrete Gronwall lemma.
\begin{lemma}
Assume that $\{a_n\}_{n=0}^N$ is a sequence of non-negative numbers satisfying
\begin{align}
    a_n\leq C_0+ \sum_{m=0}^{n-1}\beta_m a_m, \quad n=0,\ldots, N,
\end{align}
where $C_0\geq 0$ and $\beta_m\geq 0$ for $m=0,\ldots, N$. Then, we have
\begin{align}
    a_n\leq C_0\exp\left(\sum_{m=0}^{n-1}\beta_m\right), \quad n=0,\ldots, N.
\end{align}
\end{lemma}
We also need to use a slightly adapted auxilary weight function from the one found in~\cite{Walkington2014}, see also~\cite{gomez, GomezNikolic2025,DongMascottoWang2026}. That is, we define for $n=1,\ldots, N$, the piecewise linear polynomial
\begin{align}\label{eq: weight function}
    \varphi_n(t) := \begin{cases}
        1, \quad & \mbox{ on }[0,t_{n-1}],\\
        1-\lambda_n(t-t_{n-1}), \quad &\mbox{ on } [t_{n-1}, t_n],\\
        0,\quad &\mbox{ on }(t_n, T],
    \end{cases}
\end{align}
where $\lambda_n = \frac{1}{2|t_n-t_{n-1}|}$.
The following lemma will be used in the proof of the discrete embedding.
\begin{lemma}\label{lemma: computation of dtx, PphiPx}
    Let $u^\delta\in X^\delta$ and $s\in[-1,2]$. Define
    \begin{align}
    y^\delta = \projectionHtemporal (\varphi_n\projectionHtemporal  u^\delta)
    \end{align}
    There holds the inequality
    \begin{align}
        \langle \partial_t u^\delta, y^\delta\rangle_{L_2(I; H_\delta^s)} \geq \frac14 \|u^\delta(t_n)\|^2_{H_\delta^s} - \frac12\|u^\delta(0)\|^2_{H_\delta^s} + \frac{\lambda_n}{2}\|u^\delta\|^2_{L_2(I_n; H_\delta^s)}.
    \end{align}
\end{lemma}
\begin{proof}
    We follow the reasoning found in \cite{gomez, Walkington2014}. write
    \begin{align*}
        \langle \partial_t u^\delta, y^\delta\rangle_{L_2(I;{H_\delta^s})} &= \langle \partial_t u^\delta,(\varphi_n\projectionHtemporal  u^\delta)\rangle_{L_2(I;{H_\delta^s})}\\
        &=\underbrace{\langle \partial_t u^\delta, \varphi_n u^\delta\rangle_{L_2(I;{H_\delta^s})}}_{J_1} + \underbrace{\langle \varphi_n\partial_t u^\delta, ( \projectionHtemporal -\identity )u^\delta\rangle_{L_2(I;{H_\delta^s})}}_{J_2}.
    \end{align*}
    Thanks to $\frac12\partial_t \langle u^\delta, \varphi_n u^\delta\rangle_{L_2(I;{H_\delta^s})} = \langle \partial_tu^\delta, \varphi_n u^\delta\rangle_{L_2(I;{H_\delta^s})} + \frac12\langle u^\delta, \varphi_n' u^\delta\rangle_{L_2(I;{H_\delta^s})}$, we can compute
    \begin{align*}
        J_1 &= \int_0^T\frac12\partial_t \langle u^\delta, \varphi_n u^\delta\rangle_{{H_\delta^s}}dt - \frac12\langle u^\delta, \varphi_n' u^\delta\rangle_{L_2(I;{H_\delta^s})}\\
        &= \frac14\|u^\delta(t_n)\|_{H_\delta^s}^2 - \frac12\|u^\delta(0)\|_{H_\delta^s}^2 + \frac{\lambda_n}{2}\|u^\delta\|_{L_2(I_n;{H_\delta^s})}^2,
    \end{align*} 
    where we used that $\varphi_n$ is continuous on $[0,t_n]$, $\varphi_n(0)=1$, $\varphi_n(t_n)=\frac12$, and $\varphi_n'=-\lambda_n$ on $[t_{n-1}, t_n]$.

    Thanks to $\varphi_n\equiv 1$ on $[0,t_{n-1}]$, we have
    \begin{align*}
        J_2 = \int_{t_{n-1}}^{t_n}\langle \varphi_n\partial_t u^\delta, (\projectionHtemporal - \identity )u^\delta\rangle_{H_\delta^s}dt. 
    \end{align*}
    To continue, we write $(\projectionHtemporal -\identity)u^\delta = -\alpha_kL_k$, where $\alpha_k\in V^\delta$, and $L_k$ is the $k$-th Legendre polynomial on $[t_{n-1}, t_n]$. Then, upon using the identity $\int_{t_{n-1}}^{t_n}\varphi_n L_k'L_kdt = -\frac{k}{4k+2}$, we obtain
    \begin{align*}
        J_2 = \int_{t_{n-1}}^{t_n}\varphi_n L_k'L_k\langle\alpha_k, -\alpha_k\rangle_{H_\delta^s} dt = \frac{k}{4k+2}\|\alpha_k\|_{H_\delta^s}^2\geq 0.
    \end{align*}
\end{proof}
In the following we write 
$$\spatialB^\delta(q^\delta,p^\delta):=(\partial_t q^\delta - \projectionHtemporal p^\delta, \partial_t p^\delta + \projectionHtemporal A^\delta q^\delta).$$
We are now ready to prove our discrete embedding.
\begin{theorem}\label{theorem: discrete embedding}
    For $s\in [-1,1]$, define $\cX_s:=L_\infty(I; H_\delta^{s+1})\times L_\infty(I; H_\delta^s)$. If $\nonspdpartA \not\equiv 0$, assume that $$\max_n|t_{n}-t_{n-1}|$$ is small enough. Furthermore, if $s>0$, additionally assume that 
    \begin{align}\label{assumtpion nonspdpartA strong}
        (\nonspdpartA(t) u)(v)\lesssim \|u\|_{V}\|v\|_{V'}.
    \end{align}
    Then, for all $(q^\delta, p^\delta)\in U^\delta$, there holds the estimate
    \begin{align*}
        \|(q^\delta,p^\delta)\|_{\cX_s}\lesssim \|\spatialB^\delta(q^\delta,p^\delta)\|_{L_1(I; H_\delta^{s+1})\times L_1(I; H_\delta^s)} + \|q^\delta(0)\|_{H_\delta^{s+1}} + \|p^\delta(0)\|_{H_\delta^s}.
    \end{align*}
\end{theorem}
\begin{proof}
    Choose $y_1^\delta = \projectionHtemporal  \varphi_n \projectionHtemporal   (\spdpartA ^\delta)^{s+1} q^\delta$ and $y_2^\delta = \projectionHtemporal  \varphi_n \projectionHtemporal   (\spdpartA ^\delta)^s p^\delta$. Then, we can compute
    \begin{equation}\label{eq: 1 proof embedding}
        \begin{aligned}
        \spatialB(q^\delta, &p^\delta) (y_1^\delta, y_2^\delta)\\
        &= \int_0^{t_n}\langle \partial_t q^\delta, y_1^\delta\rangle_H + \langle \partial_t p^\delta, y_2^\delta\rangle_H + \langle \projectionHtemporal  \nonspdpartA (t)q^\delta, \varphi_n \projectionHtemporal   (\spdpartA ^\delta)^s p^\delta\rangle_H dt
        \\&\geq \frac14\bigl(\|q^\delta(t_n)\|^2_{H_\delta^{s+1}} + \|p^\delta(t_n)\|^2_{H_\delta^s}\bigr) +\frac{\lambda_n}{2}\bigl(\|q^\delta\|^2_{L_2(I_n, H_\delta^{s+1})} + \|p^\delta\|^2_{L_2(I_n;H_\delta^s)}\bigr)\\&\qquad- \frac12\bigl(\|q^\delta(0)\|_{H_\delta^{s+1}}^2 + \|p^\delta(0)\|^2_{H_\delta^s} \bigr) +\int_0^{t_n}\langle \projectionHtemporal  \nonspdpartA (t)q^\delta,  \varphi_n \projectionHtemporal   (\spdpartA ^\delta)^s p^\delta\rangle_H dt.
        \end{aligned}
    \end{equation}
    If $s\in[-1,0]$, using the definition of $\projectionHtemporal$, the boundedness of $\varphi_n$, and~\eqref{assumption: nonspdpartA weak}, we can estimate
    \begin{equation}
        \begin{aligned}
        \int_0^{t_n}\langle \projectionHtemporal  \nonspdpartA (t)q^\delta,  \varphi_n \projectionHtemporal   (\spdpartA ^\delta)^s p^\delta\rangle_H dt&\lesssim \int_0^{t_n} \|\projectionHtemporal \nonspdpartA(t) q^\delta\|_H^2 + \|\projectionHtemporal \varphi_n(\spdpartA^\delta)^s p^\delta\|_H^2\\
        &\lesssim \int_0^{t_n} \|q^\delta\|_H^2 + \|(\spdpartA^\delta)^s p^\delta\|_H^2\\
        &\lesssim \int_0^{t_n} \|q^\delta\|_{H_\delta^{s+1}}^2 + \|p^\delta\|_{H_\delta^s}^2.
        \end{aligned} 
    \end{equation}
    If instead $s\in (0,1]$, using the $V$ and $V'$-stability of $\projectionHtemporal$ and~\eqref{assumtpion nonspdpartA strong}, we can estimate
    \begin{equation}
        \begin{aligned}
        \int_0^{t_n}\langle \projectionHtemporal  \nonspdpartA (t)q^\delta,  \varphi_n \projectionHtemporal   (\spdpartA ^\delta)^s p^\delta\rangle_H dt&\lesssim \int_0^{t_n} \|\projectionHtemporal \nonspdpartA(t) q^\delta\|_V^2 + \|\projectionHtemporal \varphi_n(\spdpartA^\delta)^s p^\delta\|_{V'}^2\\
        &\lesssim \int_0^{t_n} \|q^\delta\|_V^2 + \|(\spdpartA^\delta)^s p^\delta\|_{V'}^2\\
        &\lesssim \int_0^{t_n} \|q^\delta\|_{H_\delta^{s+1}}^2 + \|p^\delta\|_{H_\delta^s}^2.
        \end{aligned} 
    \end{equation}
    Furthermore, we can bound
    \begin{equation}\label{eq: 2 embedding}
    \begin{aligned}
        B(q^\delta, p^\delta)(y_1^\delta, y_2^\delta)&\leq \|\spatialB^\delta(q^\delta,p^\delta)\|_{L_1(I;H_\delta^{s+1})\times L_1(I;H_\delta^s)}\|(\varphi_n \projectionHtemporal  q^\delta, \varphi_n \projectionHtemporal  p^\delta)\|_{\cX_s}\\
        &\lesssim \|\spatialB^\delta(q^\delta,p^\delta)\|_{L_1(I;H_\delta^{s+1})\times L_1(I;H_\delta^s)} \|(q^\delta, p^\delta)\|_{\cX_s},
    \end{aligned}
    \end{equation}
    where we used $\varphi_n$ being bounded, and Lemma~\ref{Lemma: Ls stability Pdelta}. Combining~\eqref{eq: 1 proof embedding}--\eqref{eq: 2 embedding} results in the estimate
    \begin{align*}
        \lambda_n\bigl(\|q^\delta\|^2_{L_2(I_n, {H_\delta^{s+1}})} &+ \|p^\delta\|^2_{L_2(I_n;H_\delta^s)}\bigr)\\&\lesssim \frac{1}{\eta}\|\spatialB^\delta(q^\delta,p^\delta)\|_{L_1(I;H_\delta^{s+1})\times L_1(I;H_\delta^s)}^2 + \|q^\delta(0)\|_{H_\delta^{s+1}}^2 \\&\qquad+ \|p^\delta(0)\|_{H_\delta^s}^2 
        +\eta\|(q^\delta,p^\delta)\|_{\cX_s}^2 + \int_0^{t_n} \|q^\delta\|^2_{H_\delta^{s+1}} + \|p^\delta\|^2_{H_\delta^s}.
    \end{align*}
    Then, by applying Lemma~\ref{Lemma: inverse estimate}, and the discrete Gronwall lemma with 
    \begin{align*}
    a_i=\lambda_i\left(\|q^\delta\|^2_{L_2(I_i, H_\delta^{s+1})} + \|p^\delta\|^2_{L_2(I_i;H_\delta^s)}\right),
    \end{align*}
    and $\beta_i = \frac{1}{\lambda_i}$, $i=1,\ldots, n$, which is valid if $|t_n-t_{n-1}|$ is small enough, we obtain
    \begin{align*}
        \|(q^\delta, p^\delta)\|_{L_\infty(I_n;H_\delta^{s+1})\times L_\infty(I_n;H_\delta^s)}&\lesssim \lambda_n\left(\|q^\delta\|^2_{L_2(I_n, H_\delta^{s+1})} + \|p^\delta\|^2_{L_2(I_n;H_\delta^s)}\right)\\
        &\lesssim \frac{1}{\eta}\|\spatialB^\delta(q^\delta,p^\delta)\|_{L_1(I;H_\delta^{s+1})\times L_1(I;H_\delta^s)}^2 \\&\quad+ \|q^\delta(0)\|_{H_\delta^{s+1}}^2 + \|p^\delta(0)\|_{H_\delta^s}^2 
        +\eta\|(q^\delta,p^\delta)\|_{\cX_s}^2.
    \end{align*}
    Taking the supremum over $n$ and choosing $\eta>0$ small enough, gives the desired result.
\end{proof}

\subsection{Proof of a priori error estimates}
For the remainder of this section, denote by $\{H^s\}_{s\ge-1}$, a scale of Hilbert spaces where $H^s=[H, V]_{s, 2}$, if $s\in [0,1]$, and $H^{s} = (H^{-s})'$, if $s\in[-1,0]$, that satisfies
\begin{align}
    H^t\hookrightarrow H^s,
\end{align}
whenever $-1\leq s\leq t$. For each discretization parameter $\delta\in \mathcal{D}$, let $V^\delta\subset V$ be a finite-dimensional approximation space. Denote by
$\projectionspatial \colon V\to V^\delta$ the $V$-orthogonal projection satisfying
\begin{align}
\langle \spdpartA  \projectionspatial  \chi, \xi^\delta\rangle_H = \langle \spdpartA  \chi, \xi^\delta\rangle_H, \qquad \xi^\delta\in V^\delta.
\end{align}
We assume that the family ${\{V^\delta\}}_{\delta\in I}$ has approximation order $\ell\geq 1$, in the sense that
\begin{align}\label{eq: approximation order ell}
\|\chi-\projectionspatial \chi\|_V\lesssim h^s\|\chi\|_{H^{s+1}}, \qquad\chi\in H^{s+1},\quad 1\le s\le\ell,
\end{align}
where $h=h(\delta)$ is another discretization parameter, playing the role of a mesh-size parameter in finite element spaces.
Furthermore, for $\regularityindex\in [0,2]$, we will assume spatial $(1+\regularityindex)$-regularity, meaning that
\begin{align}\label{eq: regularity assumption}
    \|(\spdpartA)^{-1} f\|_{H^{1+\regularityindex}} \lesssim \|f\|_{H^{\regularityindex - 1}}, \quad f\in H^{\regularityindex-1}.
\end{align}
Then thanks to the Aubin--Nitsche trick it follows that
\begin{align}\label{eq: projection estimates Qx}
\|\chi-\projectionspatial \chi\|_{H^{1-\regularityindex}}\lesssim h^{s+\min\{\regularityindex, \ell\}}\|\chi\|_{H^{s+1}}, \qquad\chi\in H^{s+1},\quad 1\le s\le\ell.
\end{align}
\begin{remark}
    The spatial regularity given by~\eqref{eq: regularity assumption} is sufficient for concluding~\eqref{eq: projection estimates Qx}. However, optimal convergence rates may also holds under weaker regularity assumptions.
    
    For some second-order elliptic problems on polygonal and polyhedral domains, it is shown in~\cite[Theorem~3.3]{horger2013optimal} that in the absence of $H^2$-regularity, optimal convergence rates in the $H$-norm can still be obtained, provided that the solution is sufficiently regular.
\end{remark}
\subsubsection{Projection operators}
For the temporal part, define $\projectiontemporal \colon H^1(I)\to \cS^{0,k}_{\cJ^\delta}$ by 
\begin{align}
\projectiontemporal  \phi(t) := \phi(0) + \int_0^t\projectionHtemporal \partial_t \phi(s)\mathrm{d}s.
\end{align}
From the definition of this operator it follows that $\projectiontemporal  \phi(t_n) = \phi(t_n)$, for $n=1,\ldots, N$, and
\begin{align}
    \langle \partial_t \projectiontemporal  \phi, \psi^\delta\rangle_{L_2(I)} = \langle \partial_t \phi,\psi^\delta\rangle_{L_2(I)}, \qquad \psi^\delta\in \cS^{-1,k-1}_{\cJ^\delta}.
\end{align} 
Furthermore, in~\cite[Lemma~4.2, 4.3]{gomez}, we find the approximation estimate
\begin{align}\label{eq: projection estimates Qt}
        \|\phi - \projectiontemporal \phi\|_{L_s(I)}\lesssim \tau^{k+1}\|\phi\|_{W_s^{k+1}(I)},\quad \phi\in W_s^{k+1}(I), \quad s\in [1,\infty],
\end{align}
where $\tau=\tau(\delta):=\max_{n}|t_{n}-t_{n-1}|$, denotes the maximal time-step size, and the stability estimate
\begin{align}
    \|\projectiontemporal  \phi\|_{L_\infty(I)}\lesssim \|\phi\|_{L_\infty(I)}, \quad \phi\in C^0(I)\label{eq: stability estimate Qt}.
\end{align} 
Finally, we define the space-time projection 
\begin{align}
    \Pi^\delta := \projectiontemporal \otimes \projectionspatial \colon H^1(I)\otimes V \to X^\delta.
\end{align}
The temporal and spatial commuting properties above extend naturally to the corresponding tensor-product operators. In particular, for every $x\in H^1(I)\otimes V$ it follows that
\begin{align}\label{eq: commuting property t}
    \langle \partial_t\Pi^\delta x, y^\delta\rangle_{L_2(I;H)} = \langle  (\identity\otimes \projectionspatial ) \partial_t x, y^\delta\rangle_{L_2(I;H)},\qquad y^\delta\in W^\delta,\\
\label{eq: commuting property A}
    \langle \spdpartA \Pi^\delta x, y^\delta\rangle_{L_2(I;H)} = \langle (\projectiontemporal \otimes\identity)\spdpartA x,y^\delta\rangle_{L_2(I;H)}, \qquad y^\delta\in W^\delta.
\end{align}
From now on, we suppress the tensor notation, and note that all temporal operators commute with all spatial operators. 

In order to apply Theorem~\ref{theorem: discrete embedding}, we will make use of a computation summarized in the following lemma.
\begin{lemma}\label{lemma: computation Bdelta e}
Write $e_q^\delta= \Pi^\delta q - q^\delta$, and $e_p^\delta = \Pi^\delta p - p^\delta$. 
We have the equalities
\begin{align}
    \partial_te_q^\delta - \projectionHtemporal e_p^\delta = -\projectionspatial\projectionHtemporal\left(\projectiontemporal p - p\right) , 
\end{align}
and 
\begin{equation}
    \begin{aligned}
    \partial_t e_p^\delta + \projectionHtemporal A^\delta e_q^\delta &=\projectionH\projectionHtemporal\left((\projectionspatial-\identity)\partial_tp + (\projectiontemporal - \identity) \spdpartA q + \nonspdpartA  (\Pi^\delta q - q)\right)
    \end{aligned}
\end{equation}
\end{lemma}
\begin{proof}
In the proof we make use of some identities. Firstly, the commuting property~\eqref{eq: commuting property t} can be written as 
\begin{align}\label{eq: lemma commuting t}
    \partial_t \projectiontemporal = \projectionHtemporal \partial_t.
\end{align}
The commuting property~\eqref{eq: commuting property A}, can be written as 
\begin{align}\label{eq: lemma commuting A}
    \projectionH \spdpartA  \projectionspatial = \projectionH \spdpartA .
\end{align}
Furthermore, we have 
\begin{align}\label{eq: lemma def Adelta}
    \spdpartA ^\delta \chi^\delta  = \projectionH \spdpartA  \chi^\delta, \quad \chi^\delta\in V^\delta,
\end{align}
from which it follows that
\begin{align}\label{eq: lemma relation projectionspatial Adelta}
    \projectionspatial = (\spdpartA ^\delta)^{-1} \projectionH \spdpartA .
\end{align}
By our assumption that $g=0$, it follows that
\begin{align}\label{eq: lemma g is zero}
    \partial_t q^\delta-\projectionHtemporal p^\delta = \partial_t q - p = 0,
\end{align}
whereas for the second equation in the PDE we only have
\begin{align}\label{eq: lemma f is not zero}
    \partial_t p^\delta + \projectionHtemporal A^\delta q^\delta = \projectionH\projectionHtemporal \left(\partial_t p + A q\right).
\end{align}
Using these identities, we can compute
\begin{align*}
    \partial_te_q^\delta - \projectionHtemporal e_p^\delta&\;=\;(\spdpartA ^\delta)^{-1} \spdpartA ^\delta (\partial_te_q^\delta - \projectionHtemporal e_p^\delta)\\
    &\;\stackrel{\mathmakebox[\widthof{=}]{\eqref{eq: lemma def Adelta}}}{=}\;(\spdpartA ^\delta)^{-1} \projectionH \spdpartA  (\partial_te_q^\delta - \projectionHtemporal e_p^\delta)\\
    &\;\stackrel{\mathmakebox[\widthof{=}]{\eqref{eq: lemma g is zero}}}{=}\;(\spdpartA ^\delta)^{-1} \projectionH \spdpartA  \projectionHtemporal(\partial_t(\Pi^\delta q - q) - (\Pi^\delta p - p))\\
    &\;\stackrel{\mathmakebox[\widthof{=}]{\eqref{eq: lemma commuting A}}}{=}\;(\spdpartA ^\delta)^{-1} \projectionH \spdpartA  \projectionHtemporal(\partial_t(\projectiontemporal q - q) - (\projectiontemporal p - p))\\
    &\;\stackrel{\mathmakebox[\widthof{=}]{\eqref{eq: lemma commuting t}}}{=}\; (\spdpartA ^\delta)^{-1} \projectionH \spdpartA  \projectionHtemporal\left(-(\projectiontemporal p - p) \right)\\
    &\;\stackrel{\mathmakebox[\widthof{=}]{\eqref{eq: lemma relation projectionspatial Adelta}}}{=}\; \projectionspatial\projectionHtemporal\left(-(\projectiontemporal p - p) \right),
\end{align*}
which shows the first part of the lemma. Furthermore, we can compute
\begin{align*}
    \partial_te_p^\delta + \projectionHtemporal A^\delta e_q^\delta&\;\stackrel{\mathmakebox[\widthof{=}]{\eqref{eq: lemma f is not zero}}}{=}\;\projectionH\projectionHtemporal\left(\partial_t(\Pi^\delta p - p)+A (\Pi^\delta q - q)\right)\\
    &\;=\;\projectionH\projectionHtemporal\left(\partial_t(\Pi^\delta p - p)+\spdpartA  (\Pi^\delta q - q) + \nonspdpartA  (\Pi^\delta q - q) \right)\\
    &\;=\;\projectionH\projectionHtemporal\left((\projectionspatial-\identity)\partial_tp + (\projectiontemporal - \identity) \spdpartA q + \nonspdpartA  (\Pi^\delta q - q)\right),
\end{align*}
where in the last line we used~\eqref{eq: lemma commuting t}, and~\eqref{eq: lemma commuting A}.
\end{proof}
Define the space
$$\cS_s = L_\infty(I;H^s)\times L_\infty(I;H^s).$$
If $s\in[1-\min\{\regularityindex,\ell\}, 1]$, we now show that the error in $\cS_s$ converges with optimal rate, provided that $(q,p)$ has the required temporal and spatial regularity.
\begin{theorem}\label{theorem: a priori error estimate}
    Let $\regularityindex\in[0,2]$, and $s\in[1-\min\{\regularityindex,\ell\}, 1]$. Assume that $\kappa^\delta\gtrsim 1$, and that~\eqref{assumption: nonspdpartA weak}, and~\eqref{assumtpion nonspdpartA strong} hold. There holds the error estimate
    \begin{align}
        \|(q,p) - (q^\delta, p^\delta)\|_{\cS_s}\lesssim C(q,p) \left( h^{\ell+1-s} + \tau^{k+1}\right),
    \end{align}
    where $C(q,p)$ depends on higher order temporal derivatives and higher-order Hilbert-scale norms.
\end{theorem}
\begin{proof}
    We start with the inequality
    \begin{equation}\label{eq: sum of two estimates}
    \begin{aligned}
        \|(q, p) - (q^\delta,p^\delta)\|_{\cS_s}&\leq \|(q- \Pi^\delta q, p - \Pi^\delta p)\|_{\cS_s} + \|(q^\delta-\Pi^\delta q, p^\delta - \Pi^\delta p)\|_{\cS_s}.
    \end{aligned}
    \end{equation}
    We proceed by estimating both terms separately.
    Firstly, by writing
\begin{align}\label{eq: tensor splitting}
    \identity - \Pi^\delta = \identity - \projectiontemporal\projectionspatial  = (\identity - \projectiontemporal )\identity + \projectiontemporal (\identity - \projectionspatial ),
\end{align} 
and using~\eqref{eq: stability estimate Qt}, \eqref{eq: projection estimates Qt}, and~\eqref{eq: projection estimates Qx},
we can estimate the first term in~\eqref{eq: sum of two estimates} by
\begin{align}
    h^{\ell + 1 - s}(\|q\|_{L_\infty(I; H^{\ell+1})} + \|p\|_{L_\infty(I; H^{\ell+1})}) + \tau^{k+1}(\|q\|_{W_\infty^{k+1}(I;H^s)} + \|p\|_{W_\infty^{k+1}(I;H^s)}).
\end{align}
Using Theorem~\ref{theorem: discrete embedding}, the fact that $$(q^\delta - \Pi^\delta q)(0) =0= (p^\delta- \Pi^\delta p)(0),$$ and Lemma~\ref{lemma: computation Bdelta e}, we can estimate 
\begin{equation}
    \begin{aligned}
   \|(q^\delta-\Pi^\delta q, p^\delta - \Pi^\delta p)\|_{\cS_s}
   &\lesssim \|\spatialB^\delta(q^\delta-\Pi^\delta q, p^\delta-\Pi^\delta p)\|_{L_1(I;H_\delta^{s+1})\times L_1(I;H_\delta^s)}\\
   &\lesssim \|\projectionspatial\projectionHtemporal\left(\projectiontemporal p - p\right)\|_{L_1(I;H_\delta^{s+1})} 
   \\&\quad+  \|\projectionH\projectionHtemporal(\projectionspatial-\identity)\partial_tp\|_{L_1(I;H_\delta^s)}\\&\quad+ \|\projectionH\projectionHtemporal\left((\projectiontemporal - \identity) \spdpartA q + \nonspdpartA  (\Pi^\delta q - q)\right)\|_{L_1(I;H_\delta^s)}.
    \end{aligned}
\end{equation}
Thanks to Lemma~\ref{Lemma: Ls stability Pdelta}, the operator $\projectionHtemporal$ can be omitted from the expression above. If $s\in [-1,0]$, the first term in this estimate can be bounded as 
\begin{align}\label{eq: deal with projectionspatial 1}
    \|\projectionspatial\left(\projectiontemporal p - p\right)\|_{L_1(I;H_\delta^{s+1})} &\lesssim \|\projectiontemporal p - p\|_{L_1(I;V)} \lesssim \tau^{k+1}\|p\|_{W_1^{k+1}(I;V)}.
\end{align}
Otherwise, if $s\in (0,1]$, we can estimate the first term by
\begin{equation}\label{eq: deal with projectionspatial 2}
    \begin{aligned}
    \|\projectionspatial\left(\projectiontemporal p - p\right)\|_{L_1(I;H_\delta^2)} &=\|\spdpartA^\delta\projectionspatial\left(\projectiontemporal p - p\right)\|_{L_1(I;H)}\\&=\|\projectionH\spdpartA \left(\projectiontemporal p - p\right)\|_{L_1(I;H)}\lesssim \tau^{k+1} \|\spdpartA p\|_{W^{k+1}_1(I; H)},
    \end{aligned}
\end{equation}
where we used~\eqref{eq: lemma relation projectionspatial Adelta}.

Since $\kappa^\delta\gtrsim1$ we have that $\projectionH$ is $H^s$-stable, hence we can bound
\begin{equation}
    \begin{aligned}
        \|\projectionH(\projectionspatial-\identity)\partial_tp\|_{L_1(I;H_\delta^s)}\lesssim \|(\projectionspatial-\identity)\partial_tp\|_{L_1(I;H^s)}\lesssim h^{\ell+1-s}\|\partial_t p\|_{L_1(I;H^{\ell+1})},
    \end{aligned}
\end{equation}
\begin{equation}
    \begin{aligned}
        \|\projectionH(\projectiontemporal - \identity) \spdpartA q\|_{L_1(I;H_\delta^s)}\lesssim \|(\projectiontemporal - \identity) \spdpartA q\|_{L_1(I;H^s)}\lesssim \tau^{k+1} \|\spdpartA q\|_{W_1^{k+1}(I; H^s)},
    \end{aligned}
\end{equation}
From~\eqref{assumption: nonspdpartA weak}, and~\eqref{assumtpion nonspdpartA strong} it follows that $\nonspdpartA$ is $H^s$-stable. Therefore, we can estimate
\begin{equation}
    \begin{aligned}
        \|\projectionH \nonspdpartA  (\Pi^\delta q - q)\|_{L_1(I;H_\delta^s)}&\lesssim \|(\Pi^\delta q - q)\|_{L_1(I;H^s)}\\&\lesssim \tau^{k+1} \|q\|_{W_1^{k+1}(I; H^s)} + h^{\ell + 1 - s}\|q\|_{L_1(I; H^{\ell + 1})}.
    \end{aligned}
\end{equation}
Combining all estimates finishes the proof.
\end{proof}

\subsection{Post-processing and nodal superconvergence}
In this section, we assume that $A(t)\equiv A\in \mathcal{L}(V, V')$, where $A$ is positive definite, and that $k\geq 2$. We further assume that $f$, $q$, and $p$ possess enough regularity for the arguments in this section to hold. In this section, when writing $\lesssim$, we will allow the hidden constant to depend on $q$ and $p$ as well.

Since $k\geq 2$, using \cite[eq.~(4.3c)]{gomez}, we see that
\begin{align}\label{eq: projectiontemporal preserves integrals}
\int_0^{t_n}\projectiontemporal \chi(s)\mathrm{d}s = \int_0^{t_n} \chi(s)\mathrm{d}s, \quad n=1, \ldots, N.
\end{align}

We define the post-processed solution $(\tilde{q}^\delta,\tilde p^\delta)\in (\cS_{\cJ^\delta}^{0,k+1}\otimes V^\delta)^2$ by
\begin{subequations}
    \begin{align}
        \tilde q^\delta(t) &:= q^\delta(0) + \int_0^t p^\delta(s)\mathrm{d}s,\\
        \tilde p^\delta(t) &:= p^\delta(0) + \int_0^t -A^\delta q^\delta(s) + \projectionH\projectiontemporal f(s) \mathrm{d}s.
    \end{align}
\end{subequations}

From $\partial_t q^\delta = \projectionHtemporal p^\delta$, and $\partial_t p^\delta = \projectionHtemporal(-A^\delta q^\delta + \projectionH f)$, and using~\eqref{eq: projectiontemporal preserves integrals}, we deduce that the post-processed solution coincides with $(q^\delta, p^\delta)$ at the gridpoints of $\cJ^\delta$.



From~\cite[Lemma~3.11]{Bause_postprocessing}, one can see that the post-processed solution defined here is closely related to the one used in that article.
In that article, it is shown that their post-processed solution converges with an extra order in time in the $\cS_0$-norm. We will show that this result can be extended to the $\cS_s$-norm with $s\in[-1,1]$. 

The proof of this consists of two steps: first we show that $(q^\delta, p^\delta)$ converges with an extra order at the gridpoints of $\cJ^\delta$, and then we show that $(\partial_t\tilde q^\delta, \partial_t \tilde p^\delta)$ converges to $(\partial_t q, \partial_t p)$ at rate $\tau^{k+1}+h^{\ell+1-s}$.

\subsubsection{Nodal superconvergence}
For the nodal superconvergence, we will define a convenient discrete function in $U^\delta$ that coincides with $(\projectionspatial q,\projectionspatial p)$ at the gridpoints.
We need some setting up before we can do this. 
Define $\cR^\delta \colon H^2(I)\to \cS_{\cJ^\delta}^{0,k+1}$ by
\begin{align}
    \cR^\delta  w(t):= w(0) + \int_0^t \projectionHtemporal \projectiontemporal (\partial_t w(s))ds.
\end{align}
Furthermore, define the operator $\cE^\delta \colon H^1(I)\to \cS_{\cJ^\delta}^{0, k}$ by
\begin{align}
    \cE^\delta  w(t):= \int_0^t \projectionHtemporal (\identity - \projectiontemporal) w(s) ds.
\end{align}
Note that 
\begin{align}\label{eq: difference projectiontemporal and cR}
    \projectiontemporal w - \cR^\delta  w = \cE^\delta  \partial_t w, \quad w\in H^2(I).
\end{align}
We will also make use of the following identity which resembles a commuting property:
\begin{align}\label{eq: cR almost commutes}
    \partial_t(\cR^\delta  w) - \projectionHtemporal\cR^\delta  \partial_t w = \projectionHtemporal\cE^\delta  \partial_{tt} w, \quad w\in H^3(I).
\end{align}
From~\eqref{eq: projectiontemporal preserves integrals}, we deduce that $\cR^\delta  w(t_n) = w(t_n)$, and $\cE^\delta  w(t_n) = 0$. Moreover, thanks to~\eqref{eq: projection estimates Qt}, there holds the estimate 
\begin{align}
    \|\cE^\delta  w\|_{L_\infty(I)}\lesssim  \tau^{k+2} \|w\|_{W_\infty^{k+1}(I)}.
\end{align}
Finally, we define $(q_N^\delta, p_N^\delta)\in U^\delta$ by
\begin{align*}
    (q_N^\delta, p_N^\delta) = (\projectionspatial \cR^\delta  q, \projectionspatial \cR^\delta  p + \projectionspatial \cE^\delta  f).
\end{align*} 
To prove nodal superconvergence, we need to bound the error between $(q^\delta,p^\delta)$ and $(q_N^\delta, p_N^\delta)$, which is done in the lemma below.
\begin{lemma}
    Let $\regularityindex\in[0,2]$, and $s\in[1-\min\{\regularityindex,\ell\}, 1]$ and assume that $\kappa^\delta\gtrsim 1$. We have
    \begin{align*}
        \|(q^\delta - q_N^\delta , p^\delta - p_N^\delta)\|_{\cX_s}\lesssim \tau^{k+2} + h^{\ell+1-s}.
    \end{align*}
\end{lemma}
\begin{proof}
    We will apply Theorem~\ref{theorem: discrete embedding}. Using~\eqref{eq: cR almost commutes}, and $\partial_t q = p$, we obtain
    \begin{align*}
        \|\partial_t q_N^\delta - \projectionHtemporal p_N^\delta\|_{L_1(I;H_\delta^{s+1})} &= \|\projectionHtemporal\projectionspatial\left( \cR^\delta  \partial_t q + \cE^\delta  \partial_{tt}q - \cR^\delta  p - \cE^\delta  f\right)\|_{L_1(I;H_\delta^{s+1})}\\
        &\lesssim \|\projectionspatial\cE^\delta (\partial_{tt}q - f)\|_{L_1(I;H_\delta^{s+1})}\\
        &\lesssim \tau^{k+2},
    \end{align*}
    where in the last inequality, the arguments used in~\eqref{eq: deal with projectionspatial 1}--\eqref{eq: deal with projectionspatial 2} where used to deal with the $H_\delta^{s+1}$-norm. 
    Then, again using~\eqref{eq: cR almost commutes}, and $\partial_t p + Aq =f$, we obtain
    \begin{align*}
        \|\partial_t p_N^\delta + \projectionHtemporal &A^\delta q_N^\delta - \projectionH\projectionHtemporal f\|_{L_1(I;H^s)} \\
        &\lesssim\|\projectionspatial \left(\cR^\delta  \partial_t p + \cE^\delta \partial_{tt}p + (\identity - \projectiontemporal)f\right) + \cR^\delta  A q - \projectionH f\|_{L_1(I;H^s)}\\
        &=\|\projectionspatial \left(\cR^\delta \partial_t p + \cE^\delta \partial_{tt}p + (\identity - \projectiontemporal)f\right) + \cR^\delta (f-\partial_t p) - \projectionH f\|_{L_1(I;H^s)}\\
        &\leq\|\projectionspatial\left(\cR^\delta\partial_t p + \cE^\delta \partial_{tt}p\right) - \cR^\delta \partial_t p\|_{L_1(I;H^s)} \\&\qquad\qquad+\| \projectionspatial(\identity - \projectiontemporal)f + \cR^\delta  f - \projectionH f\|_{L_1(I;H^s)}.
    \end{align*}
    We first bound the first term as
    \begin{align*}
        \|\projectionspatial\left(\cR^\delta \partial_t p + \cE^\delta \partial_{tt}p\right) - \cR^\delta  \partial_t p\|_{L_1(I;H^s)}&=\|(\projectionspatial-\identity)\cR^\delta  \partial_t p+ \projectionspatial\cE^\delta \partial_{tt}p\|_{L_1(I;H^s)}\\
        &\lesssim h^{\ell+1-s} + \tau^{k+2}.
    \end{align*}
    The second term is bounded using~\eqref{eq: difference projectiontemporal and cR}
    \begin{align*}
        \| \projectionspatial(\identity - \projectiontemporal)f &+ \cR^\delta  f - \projectionH f\|_{L_1(I;H^s)} \\&= \|(\projectionspatial - \projectionH) f - (\projectionspatial - \identity)\projectiontemporal f - \projectiontemporal f + \cR^\delta  f\|_{L_1(I;H^s)}\\
        &=\| (\projectionspatial - \projectionH) f - (\projectionspatial - \identity)\projectiontemporal f - \cE^\delta  \partial_t f\|_{L_1(I;H^s)}\\
        &\lesssim h^{\ell+1-s} + \tau^{k+2}.
    \end{align*}
\end{proof}
\subsubsection{Convergence of derivative}
We now show that the error in the $\cS_s$-norm between $(\partial_t \tilde q^\delta, \partial_t \tilde p^\delta)$ and $(\partial_t q, \partial_t p)$ is of the order $\tau^{k+1} + h^{\ell+1-s}$. To do this, we will compare $(\partial_t \tilde q^\delta, \partial_t \tilde p^\delta)$ with the solution $(dq^\delta, dp^\delta)$ of~\eqref{eq: space-time B}--\eqref{eq: initial condition}, but with $g$, $f$, $q_0$ and $p_0$ reading as $0$, $\partial_t f$, $\partial_t q$ and $\partial_t p$ respectively. 

\begin{lemma}
    Let $\regularityindex\in[0,2]$, and $s\in[1-\min\{\regularityindex,\ell\}, 1]$. Assume that $\kappa^\delta\gtrsim 1$. 
    If $s\in (0,1]$, assume that $\projectiontemporal f = f$. We have the bound
    \begin{align}
        \|(\partial_t q - \partial_t \tilde q^\delta, \partial_t p - \partial_t \tilde p^\delta)\|_{\cS_s}\lesssim \tau^{k+1} + h^{\ell+1-s}.
    \end{align}
\end{lemma}
\begin{proof}
    From Theorem~\ref{theorem: a priori error estimate}, we can deduce that 
    \begin{align}
    \|(\partial_t q - dq^\delta, \partial_t p - dp^\delta)\|_{\cS_s}\lesssim \tau^{k+1} + h^{\ell+1-s}.
    \end{align} 
    Therefore, we only need to bound $\|(dq^\delta - \partial_t \tilde q^\delta, dp^\delta - \partial_t \tilde p^\delta)\|_{\cS_s}$. 

    Let $\tilde e_q^\delta = dq^\delta-\partial_t \tilde q^\delta$, and $\tilde e_p^\delta = dp^\delta-\partial_t \tilde p^\delta$. We compute
    \begin{equation}
        \begin{aligned}
        \partial_t \tilde e_q^\delta - \projectionHtemporal \tilde e_p^\delta &= -\partial_t p^\delta - \projectionHtemporal\left( A^\delta q^\delta - \projectionH \projectiontemporal f\right)\\
        &= \projectionH \projectionHtemporal \left(\projectiontemporal f - f\right),
        \end{aligned}
    \end{equation}
    and 
    \begin{equation}
        \begin{aligned}
        \partial_t \tilde e_p^\delta+\projectionHtemporal A^\delta \tilde e_q^\delta&= \projectionH\projectionHtemporal \partial_t f + A^\delta \partial_t q^\delta - \projectionH \partial_t (\projectiontemporal f) - \projectionHtemporal A^\delta p^\delta\\
        &= A^\delta \left(\partial_t q^\delta - \projectionHtemporal p^\delta\right)\\
        &=0.
        \end{aligned}
    \end{equation}
Furthermore, we have $\tilde e_q^\delta(0) = 0$, and 
\begin{equation}
    \begin{aligned}
    \tilde e_p^\delta(0) &= \projectionspatial\partial_tp(0) + A^\delta q^\delta(0) - \projectionH f(0)\\
    &=\projectionspatial\left(f(0) - Aq(0)\right) + \projectionH A \projectionspatial q(0) - \projectionH f(0)\\
    &=\left(\projectionspatial-\projectionH\right)\left(f(0) - Aq(0)\right).
    \end{aligned}
\end{equation}
Then by applying Theorem~\ref{theorem: discrete embedding}, we find
\begin{align*}
    \|(dq^\delta - \partial_t \tilde q^\delta, dp^\delta - \partial_t \tilde p^\delta)\|_{\cS_s}&\lesssim \|(\projectionH \projectionHtemporal \left(\projectiontemporal f - f\right), 0)\|_{L_1(I;H_\delta^{s+1})\times L_1(I;H_\delta^s)} \\&\qquad+ \|\left(\projectionspatial-\projectionH\right)\left(f(0) - Aq(0)\right)\|_{H_\delta^s} \\
    &\lesssim \tau^{k+1} + h^{\ell + 1 - s}.
\end{align*}
Here, in case $s\in(0,1]$, we had to use the additional assumption that $\projectiontemporal f= f$, since we cannot bound $\|A^\delta\projectionH \projectionHtemporal \left(\projectiontemporal f - f\right)\|_H$, because $A^\delta$ is not $H$-stable on $V^\delta$.
\end{proof}
\subsubsection{Convergence of post-processed solution}
We can now combine the results of the previous sections to conclude that the post-processed solution converges with rate $h^{\ell+1-s}+\tau^{k+2}$.
\begin{theorem}
    Let $\regularityindex\in[0,2]$, and $s\in[1-\min\{\regularityindex,\ell\}, 1]$. Assume that $\kappa^\delta\gtrsim 1$. 
    If $s\in (0,1]$, assume that $\projectiontemporal f = f$. There holds
    \begin{align*}
        \|(q,p) - (\tilde q^\delta, \tilde p^\delta)\|_{\cS_s}\lesssim h^{\ell+1-s}+\tau^{k+2}.
    \end{align*}
    Here the hidden constant may depend on $f$, $q$ and $p$.
\end{theorem}
\begin{proof}
    Let $t\in [t_{n-1}, t_n]$, we compute
    \begin{align*}
        \|q(t)-\tilde q^\delta(t)\|_{H^s}&\leq \|q(t_{n-1}) - \tilde q^\delta(t_{n-1})\|_{H^s} + \int_{t_{n-1}}^{t_n} \|\partial_t q(\tau) - \partial_t \tilde q^\delta(\tau)\|_{H^s}\mathrm{d}\tau.
    \end{align*}
    From the results of the previous sections, this converges to zero at rate $h^{\ell+1-s} + \tau^{k+2}$. Similar reasoning applies to $p$.
\end{proof}
\section{Examples}\label{section: examples}
The above abstract theory can be applied to multiple concrete settings including the wave equation, the plate problem, and elasticity problems. In this section we will highlight the first two applications and discuss the required assumptions.
\subsection{Wave equation}\label{section: wave equation example}
Let $\Omega\subset \R^d$, be a bounded polygonal/polyhedral domain with $d=1,2$ or $3$. We consider the wave equation with Dirichlet boundary conditions,
\begin{align}
    \partial_t^2 u-\divv (K(x)\nabla u)+c(t,x)u &= f
        &&\text{in } I\times\Omega,\\
    u&=0
        &&\text{on } I\times\partial\Omega.
\end{align}
We define $H=L_2(\Omega)$, and $V = H_0^1(\Omega)$. The scale of Hilbert spaces $H^s$, is given by $H^s:= H_0^1(\Omega)\cap H^s(\Omega)$, for $s\geq1$. For $t\in I$, we denote by $A(t)\colon H^1_0(\Omega)\to H^{-1}(\Omega)$ the operator given by
\begin{align}
    \langle A(t)u, v\rangle_H:=\int_\Omega K(x)\nabla u(x)\cdot \nabla v(x)+c(t,x)u(x)v(x)dx,
\end{align}
where $c\in L_\infty(I\times\Omega)$, and $K=K^T\in L_\infty(\Omega)^{d\times d}$ is uniformly positive definite.
We note that the operator $A(t)$ can be written as $A(t)=\spdpartA+\nonspdpartA(t)$, with 
\begin{align}
    \langle\spdpartA u, v\rangle_H = \int_\Omega K(x)\nabla u(x)\cdot \nabla v(x)dx,
\end{align}
and 
\begin{align}
    \langle \nonspdpartA(t) u, v\rangle_H = \int_\Omega c(t,x)u(x)v(x)dx.
\end{align}
One immediately sees that $(\nonspdpartA(t)u)(v)\leq \|c(t)\|_{L_\infty(\Omega)}\|u\|_H\|v\|_{H}$, so that~\eqref{assumption: nonspdpartA weak} is verified. Furthermore, if $c\in L_\infty(I;W^1_\infty(\Omega))$, we can bound $(\nonspdpartA(t)u)(v)\leq \|c(t)\|_{W^1_\infty(\Omega)}\|u\|_V\|v\|_{V'}$, so that~\eqref{assumtpion nonspdpartA strong} also holds.

Let $\tria^\delta$ be a conforming discretization of $\Omega$. For the spatial discretization of $V$, we choose $V^\delta = \cS_{\tria^\delta}^{0,\ell}$. As noted in Remark~\ref{remark: assumption discrete dual norm}, condition~\eqref{assumption discrete dual norm} then holds in most practical cases.

Regarding the regularity assumptions, in case $d=2$, and $K(x)$ is the identity matrix, from~\cite[Theorem~4.4.4.13, Theorem~5.1.1.4]{Grisvard} it follows that~\eqref{eq: regularity assumption} holds with $\regularityindex=1$ if all interior angles of the domain are less than $\pi$, and with $\regularityindex=2$ if all interior angles are less than $\frac{\pi}{2}$. 
For variable or anisotropic coefficients $K$, we refer to the discussion in~\cite[Section~5.2]{Grisvard}. Further results for polygonal and polyhedral domains can be found in \cite{Grisvard,Dauge,CostabelDaugeNicaise2012,LubumaNicaise1994,LubumaNicaise1995,Nicaise1997,GuoBabuska1997I,GuoBabuska1997II}. We also note that we have $\regularityindex=2$ on a square or a cube, see the remark below.
\begin{remark}
    Let $\Omega=(0,1)^d$, and consider the orthonormal basis in $L_2(\Omega)$, given by $\{e_k\}_{k\in \mathbb{N}^d}$, where
    \begin{align}
        e_k(x):=2^\frac{d}{2}\prod_{j=1}^d \sin(\pi k_j x_j).
    \end{align}
    This basis is orthogonal in $H_0^1(\Omega)$, and $-\triangle_x e_k = \mu_k e_k(x)$, where $\mu_k=\sum_{i=1}^d (k_i \pi)^2$.

    Let $f\in H_0^1(\Omega)$, with $f = \sum_{k\in \mathbb{N}^d} f_k e_k$, then $u=\sum_{k\in\mathbb{N}^d} \frac{f_k}{\mu_k} e_k$ solves $-\triangle_x u=f$. 
    For any $\alpha\in \mathbb{N}_0^d$, with $|\alpha|\leq 3$, we compute
    \begin{align}
        \|D^\alpha e_k\|_{L_2(\Omega)}^2 = \prod_{j=1}^d (\pi k_j)^{2\alpha_j} \leq \mu_k^3,
    \end{align}
    hence
    \begin{align}
        \|D^\alpha u\|_{L_2(\Omega)}^2\leq \sum_{k\in \mathbb{N}^d}\frac{f_k^2}{\mu_k^2} \mu_k^3 = \sum_{k\in\mathbb{N}^d} \mu_k f_k^2 =\|f\|_{H_0^1(\Omega)}.    
    \end{align}
    We conclude that $u\in H^3(\Omega)$.
\end{remark}
\subsection{Plate equation}\label{section: plate equation}
Let $\Omega\subset\mathbb{R}^2$ be a bounded polygonal domain.
We consider the plate equation with homogeneous clamped
boundary conditions,
\begin{align}
    \partial_t^2 u+\triangle_x^2u+c(t,x)u &= f
        &&\text{in } I\times\Omega,\\
    u=\partial_nu &=0
        &&\text{on } I\times\partial\Omega.
\end{align}
We define $H=L_2(\Omega)$ and $V=H_0^2(\Omega)$, with
\begin{align}
    \|\cdot\|_V:=\|\triangle_x \cdot\|_{H}.
\end{align}
The scale of Hilbert spaces $H^s$, is given by $H^s:= H_0^2(\Omega)\cap H^{2s}(\Omega)$, for $s\geq1$.

For $c\in L_\infty(I\times\Omega)$, define
$A(t)\colon V\to V'$ by
\begin{align}
    \langle A(t)u,v\rangle_{V',V}
    :=\int_\Omega
        \triangle_x u\triangle_xv+c(t,x)uv\,dx.
\end{align}
We write $A=\spdpartA+\nonspdpartA$, where
\begin{align}
    \langle\spdpartA u,v\rangle_{V',V}
        &:=\int_\Omega \triangle_x u\triangle_x v\,dx,\\
    \langle\nonspdpartA(t)u,v\rangle_{V',V}
        &:=\int_\Omega c(t,x)uv\,dx.
\end{align}
The assumption~\eqref{assumption: nonspdpartA weak} is verified by the estimate
\begin{align}
    |\langle\nonspdpartA(t)u,v\rangle_{V',V}|
    \leq
    \|c(t)\|_{L_\infty(\Omega)}\|u\|_H\|v\|_H.
\end{align}
If, moreover,
$c\in L_\infty(I;W^{2,\infty}(\Omega))$, we can estimate
\begin{align}
    \|c(t)u\|_V
    \lesssim
    \|c(t)\|_{W^{2,\infty}(\Omega)}\|u\|_V,
\end{align}
which verifies~\eqref{assumtpion nonspdpartA strong}.

Let $\tria^\delta$ be a conforming discretization of $\Omega$. For $V^\delta$ we can choose for example the Hsieh-Clough-Tocher (HCT) macro-element finite element space $V_{\text{HCT}}$ or the Argyris finite element space $V_\text{Arg.}$. On quasi-uniform meshes, these spaces possess the following approximation properties:
\begin{align}
    \inf_{\chi^\delta\in V_{\text{HCT}}}\|\chi-\chi^\delta\|_V\lesssim h^{s} \|\chi\|_{H^{s+2}(\Omega)}, \quad \chi\in H^{s+2}(\Omega),\quad 0\leq s\leq 2, \\
    \inf_{\chi^\delta\in V_{\text{Arg.}}}\|\chi-\chi^\delta\|_V\lesssim h^{s} \|\chi\|_{H^{s+2}(\Omega)},\quad \chi\in H^{s+2}(\Omega), \quad 0\leq s\leq 4,
\end{align}
where $h$ is the meshsize, see \cite{ciarlet2002finite}. Upon defining the abstract discretization parameter $h(\delta) := h^2$, we find that $\ell=1$ for $V_{\text{HCT}}$, and $\ell=2$ for $V_\text{Arg.}$, in the sense of~\eqref{eq: approximation order ell}.

Regarding the regularity assumptions, we refer to~\cite[Theorem~2]{BlumRannacher}. For example, there it is proven that if the interior angles of the domain are less than approximately $126.3$ degrees, there holds the estimate
\begin{align}\label{eq: plate regularity}
    \|\spdpartA^{-1}f\|_{H^4(\Omega)}
        &\lesssim\|f\|_{L_2(\Omega)},
\end{align}
that is, ~\eqref{eq: regularity assumption} holds with $\regularityindex=1$.
If this is the case, from Theorem~\ref{theorem: a priori error estimate} we can expect the convergence rate
\begin{align}
    \|(q,p)-(q^\delta, p^\delta)\|_{L_\infty(I; H^{2s}(\Omega))\times L_\infty(I;H^{2s}(\Omega))}\lesssim h^{2(\ell + 1 - s)} + \tau^{k+1},\quad s\in [0,1],
\end{align}
where $\ell=1$ for $V_{\text{HCT}}$, and $\ell=2$ for $V_\text{Arg.}$, provided $(q,p)$ possess sufficient spatial and temporal regularity.

For the above estimate, we do not need~\eqref{assumption discrete dual norm} to hold. However, if the mesh is quasi-uniform it is easy to show that~\eqref{assumption discrete dual norm} holds anyway. One can construct a Scott-Zhang type projector $\cP^\delta_{\text{SZ}}$ using techniques from~\cite{GiraultScott}, mapping into either $V_{\text{HCT}}$, or $V_{\text{Arg.}}$, with the property
\begin{align}
    \|\chi - \cP^\delta_{\text{SZ}}\chi\|_{H^s(\Omega)}\lesssim h^{\ell-s} \|\chi\|_{H^\ell},\quad 0\leq s\leq \ell\leq 2,
\end{align}
from which we can conclude 
\begin{align}
    \|\projectionH \chi\|_{H_0^2(\Omega)}\lesssim h^{-2}\|\projectionH \chi - \cP^\delta_{\text{SZ}}\chi\|_{L_2(\Omega)}+\|\cP^\delta_{\text{SZ}}\chi\|_{H_0^2(\Omega)}\lesssim \|\chi\|_{H_0^2(\Omega)}.
\end{align}






\section{Numerical experiment}\label{section: Numerics}
The continuous Galerkin method was implemented using the finite element
library \texttt{NGSolve}~\cite{ngsolve}, together with the wrapper used for the numerical experiments in~\cite{306.65}.
\subsection{A smooth solution on an L-shaped domain}

For this experiment, we take
\[
    \Omega=(-1,1)^2\setminus\bigl([0,1]\times[0,1]\bigr),
    \qquad I=[0,1],
\]
and consider the wave equation as in Section~\ref{section: wave equation example}, with $A=-\Delta_x$. We note that for this domain, we have limited regularity. Namely, we only have $\regularityindex< 
\frac23$, limiting the applicability of Theorem~\ref{theorem: a priori error estimate} to optimal convergence rates in $\cS_{s}$, with $s\in(\frac{1}{3}, 1]$. 
We prescribe the solution
\[
    q(x,y,t)=\sin(\pi x)\sin(\pi y)\cos(\sqrt{2}\pi t),
    \qquad p=\partial_t q,
\]
which corresponds to data $f=0$, $q_0(x,y)=\sin(\pi x)\sin(\pi y)$, and $p_0=0$.

Let $\tria_0$ be the inital triangulation of the L-shaped domain. This initial
triangulation consists of twelve triangles obtained by cutting each
of the three unit squares forming $\Omega$ along both diagonals.

At refinement level $n\in\mathbb N_0$, the temporal grid
$\mathcal J^\delta$ is constructed by dividing $I=[0,1]$ into $2^n$
equal subintervals, and the spatial triangulation $\tria^\delta$
is obtained by applying $2n$ uniform bisections to $\tria_0$. It follows that $h(\delta)\eqsim\tau(\delta)\eqsim 2^{-n}$,
where $h(\delta)$ and $\tau(\delta)$ denote the respective mesh
sizes of $\tria^\delta$ and $\cJ^\delta$.

\begin{figure}
    \centering
    \includegraphics[width=0.45\textwidth]{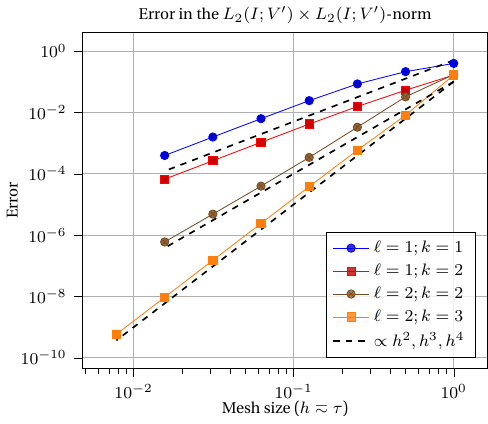}
    \caption{The errors of the numerical solution}\label{figure:l-shaped domain}
\end{figure}

Figure~\ref{figure:l-shaped domain} shows the $L_2(I;V')\times L_2(I;V')$-error of the numerical approximation $(q^\delta, p^\delta)$ for different values of $\ell$ and $k$. Here, the spatial dual norms are approximated by
solving auxiliary Poisson problems using finite element spaces of higher
polynomial degree. Furthermore, we have opted for the $L_2$-norm in time instead of the $L_\infty$-norm for computability reasons. Notice that in the case $\ell=2$, and $k=3$ we observe fourth order convergence. In view of the limited elliptic regularity of the domain, this convergence rate is better than expected. However, as discussed in Remark~\ref{remark: assumption discrete dual norm}, additional solution regularity can sometimes compensate for the reduced operator regularity.

\subsection{Plate equation}
For this experiment choose $\Omega=(0,1)^2$, and $I=[0,1]$. We consider the plate equation as described in Section~\ref{section: plate equation}, with $A=(\triangle_x)^2$. Since all interior angles of the domain are less then $126.3$ degrees, we have the regularity estimate~\eqref{eq: plate regularity}, that is $\regularityindex\geq1$.

We prescribe the solution
\begin{align}
    q(x,y,t)=\phi(x,y)\cos(2\pi t),\qquad p(x,y,t)=\partial_t q(x,y,t)=-2\pi\phi(x,y)\sin(2\pi t),
\end{align}
where 
\begin{align}
    \phi(x,y)=256x^2(1-x)^2y^2(1-y)^2.
\end{align}

Let $\tria_0$ be the initial triangulation of $\Omega$. This initial triangulation consist of two triangles, obtained by cutting $\Omega$ along the diagonal through the origin.
At refinement level $n\in\N_0$, the temporal grid $\cJ^\delta$ is constructed by dividing $I=[0,1]$ into $2^n$ equal subintervals, and the spatial triangulation $\tria^\delta$ is obtained by applying $n$ uniform bisections to $\tria_0$. It follows that $h^2\eqsim \tau(\delta)\eqsim 2^{-n}$, where $h$ and $\tau(\delta)$ denote the respective mesh size of $\tria^\delta$ and $\cJ^\delta$. The abstract discretization parameter $h(\delta)$ used in~\eqref{eq: approximation order ell} is chosen as $h^2$, so that $h(\delta)\eqsim \tau(\delta)$.

For $V^\delta$, we use the \texttt{NGSolve} implementation of the HCT element. Here the HCT element is not implemented directly. Instead, after subdividing each triangle of $\tria^\delta$ into three subtriangles using the Alfeld split, the implementation provides a $C^0$-continuous space of piecewise cubic polynomials on this resulting subdivision. The required $C^1$-continuity can then manually be enforced using Lagrange multipliers. In the same way, higher polynomial degrees on the subtriangles are also supported. With the choice $h(\delta)=h^2$, piecewise cubic, quartic, and quintic polynomials correspond to approximation orders $\ell=1$, $\ell=\frac32$, and $\ell=2$, respectively, in the sense of~\eqref{eq: approximation order ell}.

\begin{figure}
    \centering
    \includegraphics[width=0.45\textwidth]{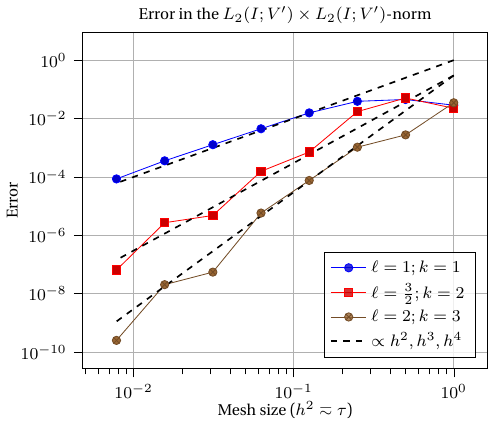}
    \caption{The errors of the numerical solution}\label{figure:plate equation}
\end{figure}

Figure~\ref{figure:plate equation} shows the $L_2(I;V')\times L_2(I;V')$-error of the numerical approximation $(q^\delta,p^\delta)$ for different values of $\ell$ and $k$. Here, $V'=(H_0^2(\Omega))'$, and this spatial dual norm is approximated by solving an auxiliary clamped biharmonic problem using finite element spaces of higher polynomial degree. For $\ell=\frac32$ and $k=2$, we observe third-order convergence, whereas for $\ell=2$ and $k=3$, we observe fourth-order convergence. These rates are optimal with respect to the mesh size. However, given the amount of regularity available, Theorem~\ref{theorem: a priori error estimate} only applies to $\cS_s$ for $s\in[0,1]$, whereas the dual norm corresponds to $s=-1$. As in the previous section, the observed rates go beyond the conclusions of that theorem under the regularity assumptions verified here.
\section{Outlook}
In this article, we proved discrete stability results for the continuous Galerkin method. Using these results we have proven a priori convergence rates, and established an extra order of convergence in time for a post-processed solution. The applications of these stability estimates are probably not limited to these two results. We expect that both this discrete stability result, and also its continuous counterpart in Theorem~\ref{theorem: embedding}, will find applications for computable a posteriori error estimation in reduced order modelling. 

A further direction is to investigate whether analogous stability estimates, valid on a scale of spaces of varying spatial regularity, can be established for discontinuous Galerkin time discretizations or other methods for hyperbolic systems.
\section{Acknowledgements}
SG and HMon acknowledge support from the DEPMAT project (NWO project number N21022h).
\bibliographystyle{alpha}
\bibliography{ref}
\end{document}